\documentclass[a4paper,12pt,reqno]{amsart}
\usepackage[margin=25mm]{geometry}
\usepackage[T1]{fontenc}
\usepackage{lmodern,amsmath,amssymb,amsthm,mathtools,microtype}
\usepackage{booktabs,enumitem,needspace}
\usepackage{xcolor}
\usepackage{cite}
\usepackage{hyperref}
\DeclareRobustCommand{\rev}[1]{{#1}}
\hypersetup{
  colorlinks=false,
  pdfborder={0 0 1},
  linkbordercolor={1 0 0},
  citebordercolor={0 1 0},
  urlbordercolor={0 1 1}
}
\allowdisplaybreaks[4]
\numberwithin{equation}{section}
\newtheoremstyle{dwzremark}
  {\topsep}{\topsep}
  {\normalfont}{0pt}
  {\normalfont\bfseries}{.}{0.5em}{}
\newtheoremstyle{dwzproposition}
  {\topsep}{\topsep}
  {\normalfont\itshape}{0pt}
  {\normalfont\bfseries}{.}{0.5em}{}
\newtheorem{theorem}{Theorem}[section]
\newtheorem{lemma}{Lemma}[section]

\theoremstyle{dwzremark}

\theoremstyle{plain}

\theoremstyle{remark}

\theoremstyle{dwzremark}
\newtheorem{remark}{Remark}[section]
\theoremstyle{remark}

\theoremstyle{dwzproposition}
\newtheorem{proposition}{Proposition}[section]
\theoremstyle{remark}

\newcommand{\be}{\begin{equation*}}
	\newcommand{\ee}{\end{equation*}}
\newcommand\bes{\begin{eqnarray}} \newcommand\ees{\end{eqnarray}}
\newcommand{\bess}{\begin{eqnarray*}}
	\newcommand{\eess}{\end{eqnarray*}}

\newcommand{\R}{\mathbb R}
\newcommand{\Ph}{\mathbb P_h}

\newcommand{\dd}{\,dx}

\title[Stability for the 3D Boussinesq system]{Global stability for the 3D anisotropic Boussinesq system in the whole space}
\author[L. Du]{Lili Du}
	\address{School of Mathematics, Sichuan University, Chengdu 610065, PR China}
	\email{{dulili@scu.edu.cn}}
\author[M. Wan]{Mengru Wan*}
\address{School of Mathematics, Sichuan University, Chengdu 610065, PR China}
\email{{wanmengru@stu.scu.edu.cn}}

\thanks{$^*$ Corresponding author.}
\begin{document}
\begin{abstract}
In a recent work, Wu and Zhang [\emph{Nonlinearity} {34} (2021), 5456--5484] first investigated
global $H^2$ stability near the hydrostatic equilibrium for the 3D
Boussinesq system with horizontal velocity dissipation and vertical thermal
diffusion in a vertically periodic domain under symmetry assumptions,
leaving the corresponding stability problem in the whole space $\mathbb R^3$ open. In this paper, we resolve this open problem by proving global stability in the whole space without any symmetry assumptions.

The main difficulty lies in controlling the highest-order nonlinear terms of the temperature equation in the absence of vertical viscosity and horizontal thermal diffusion. Moreover, the vertical Poincar\'e inequality used in the periodic stability argument is unavailable in $\mathbb R^3$.

Our proof is based on the horizontal Helmholtz decomposition. The key step is to establish a nonlinear space--time estimate for the horizontally divergence-free component by combining horizontal frequency localization with heat semigroup estimates. This estimate involves only the \(H^2\) velocity energy and horizontal dissipation. Together with vertical integration by parts for the gradient component, it yields time-integrated bounds for the highest-order temperature transport terms, with constants independent of the time interval, and closes the global \(H^2\) energy estimates.
\end{abstract}
\maketitle
\section{Introduction and main result}\label{sec:intro}
The Boussinesq approximation dates back to Oberbeck's work in 1879
and Boussinesq's formulation in 1903~\cite{Oberbeck1879,Zeytounian2003}. Density variations are retained
in the buoyancy force and neglected elsewhere, so that thermal effects can be captured within an incompressible model. The resulting
equations are widely used to model thermal convection and stratified
atmospheric and oceanic flows~\cite{Pedlosky1987,Vallis2017}. For stratified flows, a central problem is to understand the stability and large-time behavior of solutions near hydrostatic equilibrium~\cite{Gill1982,Majda2003}. Including anisotropic velocity dissipation and thermal diffusion, the standard Boussinesq system takes the form
\begin{equation}\label{standard-boussinesq}
\begin{cases}
\partial_tU+U\cdot\nabla U+\nabla P
=\nu_1\partial_{11}U+\nu_2\partial_{22}U+\nu_3\partial_{33}U+\Theta e_3,\\
\partial_t\Theta+U\cdot\nabla\Theta
=\kappa_1\partial_{11}\Theta+\kappa_2\partial_{22}\Theta+\kappa_3\partial_{33}\Theta,\\
\nabla\cdot U=0,
\end{cases}
\end{equation}
where $U=(U_1,U_2,U_3)$, $P$, and $\Theta$ denote the velocity,
scalar pressure, and temperature, respectively, and $e_3=(0,0,1)$ is the vertical unit vector. We write
$\partial_i:=\frac{\partial}{\partial x_i}$ and
$\partial_{ii}:=\partial_i^2$, $i=1,2,3$. The nonnegative constants $\nu_j,\kappa_j$, $j=1,2,3$,
are the coefficients of velocity dissipation and thermal
diffusion in the corresponding directions. These coefficients allow viscosity and thermal diffusion
to have different strengths in different directions, as in
models of anisotropic geophysical flows~\cite{CheminEtAl2000,CheminEtAl2006,MiaoZheng2014}.
Taking $\nu_1=\nu_2=\nu_3>0$ and
$\kappa_1=\kappa_2=\kappa_3>0$ gives the usual fully dissipative system.
Setting some coefficients to zero while retaining dissipation in the remaining terms yields a system with partial dissipation.
\subsection{The model and the stability problem}
Wu and Zhang~\cite{WuZhang2021} first studied the stability problem
for the particular configuration
$\nu_1=\nu_2=\nu>0$, $\nu_3=0$,
$\kappa_1=\kappa_2=0$, and $\kappa_3=\kappa>0$.
The corresponding system features horizontal velocity dissipation and vertical thermal diffusion,
\begin{equation*}
\begin{cases}
\partial_tU+U\cdot\nabla U+\nabla P
=\nu\partial_{11}U+\nu\partial_{22}U+\Theta e_3,\\
\partial_t\Theta+U\cdot\nabla\Theta
=\kappa\partial_{33}\Theta,\\
\nabla\cdot U=0.
\end{cases}
\end{equation*}
The hydrostatic equilibrium is given by
\[
U^{\mathrm{(0)}}\coloneqq0,\qquad
\Theta^{\mathrm{(0)}}\coloneqq x_3,\qquad
P^{\mathrm{(0)}}\coloneqq\frac{1}{2}x_3^2.
\]
This equilibrium describes a stratified fluid at rest, with
pressure and buoyancy forces in balance.
Introducing the perturbation variables
\[
u\coloneqq U,\qquad
\theta\coloneqq\Theta-x_3,\qquad
p\coloneqq P-\frac{1}{2}x_3^2
\]
yields
\begin{equation}\label{system}
\begin{cases}
\partial_tu+u\cdot\nabla u+\nabla p
=\nu\Delta_hu+\theta e_3,\\
\partial_t\theta+u\cdot\nabla\theta+u_3
=\kappa\partial_{33}\theta,\\
\nabla\cdot u=0,\\
(u,\theta)|_{t=0}=(u_0,\theta_0),
\end{cases}
\end{equation}
where $\Delta_h:=\partial_{11}+\partial_{22}$.
As explained in~\cite{WuZhang2021}, the global stability
analysis of \eqref{system} poses two main difficulties:
\begin{enumerate}[label=(\roman*),leftmargin=*,itemsep=2pt,topsep=4pt]
\item The absence of horizontal thermal diffusion may allow
temperature gradients to grow when the Lipschitz norm of the
velocity is not integrable over $[0,\infty)$.
\item The velocity equation has no vertical viscosity, while the
buoyancy force may drive the growth of velocity gradients.
\end{enumerate}
A key observation by Wu and Zhang~\cite{WuZhang2021} is that a suitable choice of spatial domain and symmetry conditions allows the vertical Poincar\'{e} inequality to directly control both \(u_3\) and \(\theta\). By exploiting this structural property, they successfully established global \(H^2\) stability on \(\Omega=\mathbb R^2\times\mathbb T\), where \(\mathbb T=[-\frac{1}{2},\frac{1}{2}]\) is a periodic box, for sufficiently small initial data \(u_0=(u_{01},u_{02},u_{03})\) and \(\theta_0\) satisfying
\[
u_{01},u_{02}\text{ are even in }x_3,\qquad
u_{03},\theta_0\text{ are odd in }x_3.
\]
These symmetry conditions
are preserved by the evolution and imply
\[
\int_{\mathbb T}u_3(x_h,x_3,t)\,dx_3=0,\qquad
\int_{\mathbb T}\theta(x_h,x_3,t)\,dx_3=0,
\]
where $x_h:=(x_1,x_2)$.
Consequently, the Poincar\'e inequality and the
incompressibility condition yield the fundamental inequalities
\[
\|u_3\|_{L^2(\Omega)}
\le C\|\nabla_hu\|_{L^2(\Omega)},\qquad
\|\theta\|_{L^2(\Omega)}
\le C\|\partial_3\theta\|_{L^2(\Omega)},
\]
where $\nabla_h:=(\partial_1,\partial_2)$. These inequalities are crucial for controlling the nonlinear
terms in the $H^2$ energy estimates.

{In the whole space $\mathbb R^3$, these Poincar\'e estimates
are unavailable. The difficulties described in (i) and (ii)
must therefore be addressed using the directional dissipation
in \eqref{system}. Wu and Zhang~\cite[p.~5458]{WuZhang2021}
explicitly stated:}
\begin{quote}
\itshape
``In fact, when the spatial domain is the whole space
$\mathbb R^3$, the stability problem (1.3) remains an
important open problem.''
\end{quote}
Here, system (1.3) in the above quotation corresponds to system \eqref{system} in the present paper. This open problem was also noted
in~\cite[p.~2]{JianChenChen2023}.

In this paper, we resolve this open problem by
establishing global $H^2$ stability in the whole space $\mathbb R^3$ for sufficiently small initial data without any symmetry assumptions.
\subsection{Related results}
As a fundamental model in fluid dynamics, the Boussinesq system
has attracted considerable attention, particularly regarding
global regularity, stability, and large-time behavior under
partial dissipation. In two dimensions, the literature has seen substantial progress in global regularity and well-posedness~\cite{CaoWu2013,Chae2006,DanchinPaicu2011,
HouLi2005,JiuMiaoWuZhang2014,LariosLunasinTiti2013,LiTiti2016},
as well as in stability and large-time behavior~\cite{AdhikariBenSaidPandeyWu2022,BenSaidPandeyWu2022,
DoeringWuZhaoZheng2018,TaoWuZhaoZheng2020,ZhouWu2026}. For an overview of the two-dimensional theory with partial
or fractional dissipation, see~\cite{Wu2016}.

In three dimensions, global weak solvability and small-data global well-posedness have been established for \eqref{standard-boussinesq} with $
\nu_1=\nu_2=\nu_3=\nu>0, \kappa_1=\kappa_2=\kappa_3=0
$~\cite{DanchinPaicu2008}. These results extend the classical
Leray and Fujita--Kato theories to this system, with global
well-posedness established under suitable Besov regularity assumptions and scaling-invariant smallness conditions.  This smallness requirement can be removed for suitably regular axisymmetric initial data with swirl-free velocity: global well-posedness holds with full viscosity and isotropic thermal diffusivity \(\kappa\ge0\), including the case \(\kappa=0\)~\cite{HmidiRousset2010}.
Removing vertical dissipation introduces a further difficulty
in the $H^1(\mathbb R^3)$ estimates for the velocity. For the system \eqref{standard-boussinesq} with
$
\nu_1=\nu_2=\kappa_1=\kappa_2=1, \nu_3=\kappa_3=0$,
Miao and Zheng~\cite{MiaoZheng2013} used the
axisymmetric structure and the vorticity--temperature coupling
to establish global well-posedness for large initial data satisfying suitable regularity conditions.
The further reduction to $\nu_1=\nu_2=\nu>0$ and $\nu_3=\kappa_1=\kappa_2=\kappa_3=0$ was treated
in~\cite{MiaoZheng2014} under stronger temperature regularity
and additional support restrictions. For further related results under other dissipation configurations, we refer to~\cite{HmidiRousset2011,Sulaiman2012,YangJiuWu2018,
LinSuoJinWu2026}.

Beyond global regularity and well-posedness, stability near hydrostatic
equilibrium concerns whether small perturbations remain
uniformly small for all time. This problem has attracted
considerable attention~\cite{JianChenChen2023,JiangWeiYang2023,LinLiuGuoYou2024,
MaLi2023,WanZhou2026}.
With full viscosity and no thermal diffusion,
global stability has been established in
$\mathbb R^2\times(0,1)$~\cite{DongSun2024}
and $\mathbb T^2\times[-1,1]$~\cite{JangKim2023}
under slip boundary conditions and the respective assumptions on the initial data. These results show that thermal diffusion can be absent when full viscosity is retained. A further issue is to determine which combinations of viscous and thermal dissipation ensure stability when viscosity itself acts only in selected directions.

For the whole-space system with horizontal viscosity
and horizontal thermal diffusion,
\[
\nu_1=\nu_2=\nu>0,\quad \nu_3=0,
\qquad
\kappa_1=\kappa_2=\kappa>0,\quad \kappa_3=0,
\]
global $H^2(\mathbb R^3)$ stability was established
in~\cite{ShangXu2021}, together with
the qualitative large-time behavior
\[
\|\nabla_hu(t)\|_{H^1(\mathbb R^3)}
+\|\nabla_h\theta(t)\|_{H^1(\mathbb R^3)}
\longrightarrow0
\qquad\text{as }t\longrightarrow\infty.
\]
Explicit decay rates were also obtained there for
the corresponding linearized system. The problem of optimal decay for the nonlinear system
was subsequently resolved in~\cite{JiYanWu2022}.
Besides establishing small-data global
$H^m(\mathbb R^3)$ stability for $m\ge2$,
that work obtained decay rates matching those of
the horizontal heat equation under additional
smallness assumptions in $H^4(\mathbb R^3)$ and
negative-order horizontal Sobolev norms, including
those of the first vertical derivatives. In a further study~\cite{ChengJiTianWu2025} concerning the
regularity needed for stability, global stability was
established under the smallness condition
\[
\|u_0\|_{H^1(\mathbb R^3)}
+\|\theta_0\|_{H^1(\mathbb R^3)}\le\varepsilon,
\]
without requiring higher Sobolev norms to be small when
higher regularity is present initially. For quantitative decay in $L^p$ spaces, precise $L^1$--$L^p$
estimates were obtained in~\cite{FujiiLi2026} under stronger
regularity and integrability assumptions.

The results discussed in the preceding paragraph
retain horizontal thermal diffusion, which directly
controls horizontal temperature derivatives.
For \eqref{system}, the dissipative terms are instead
\[
\nu\Delta_hu
\qquad\text{and}\qquad
\kappa\partial_{33}\theta.
\]
The temperature diffusion controls
$\|\partial_3\theta\|_{H^2(\mathbb R^3)}^2$,
but provides no direct control of
$\|\nabla_h\theta\|_{H^2(\mathbb R^3)}^2$.
For this configuration, the periodic result
in~\cite{WuZhang2021} uses symmetry and the vertical
Poincar\'e inequality to control the nonlinear terms. However, the vertical Poincar\'e inequality is unavailable in \(\mathbb R^3\). The nonlinear terms must therefore be estimated using the available dissipation, despite the absence of vertical viscosity and horizontal thermal diffusion.

The main purpose of this work is to resolve this open problem raised by
Wu and Zhang~\cite{WuZhang2021} by establishing global \(H^2\) stability in \(\mathbb R^3\), without any symmetry assumptions. The key estimates bound the time integrals of the highest-order temperature transport terms using only the \(H^2\) energy and the available directional dissipation. The proof strategy is presented in Subsection~\ref{1.4}.
\subsection{Main result}
From now on, we consider \eqref{system} in the whole space
$\mathbb R^3$.
All function spaces are over $\R^3$ unless otherwise specified.
We write
\[
\|(u,\theta)\|_{H^2(\mathbb R^3)}^2\mathrel{\coloneqq}\|u\|_{H^2(\mathbb R^3)}^2+\|\theta\|_{H^2(\mathbb R^3)}^2.
\]
Our main result is as follows.
\begin{theorem}\label{main}
Let $\nu,\kappa>0$. There exist constants $\varepsilon_0>0$
and $C>0$, depending only on $\nu$ and $\kappa$, such that if the initial data $(u_0,\theta_0)\in H^2(\mathbb R^3)$ satisfy
$\nabla\cdot u_0=0$ and
\[
\|(u_0,\theta_0)\|_{H^2(\mathbb R^3)}\le\varepsilon,
\qquad 0<\varepsilon\le\varepsilon_0,
\]
then \eqref{system} admits a unique global solution
$(u,\theta)\in C([0,\infty);H^2(\mathbb R^3))$ satisfying
\begin{align}
&\sup_{t\ge0}\left(\|u(t)\|_{H^2(\mathbb R^3)}^2+\|\theta(t)\|_{H^2(\mathbb R^3)}^2\right)\notag\\
&+\int_0^\infty\left(
\nu\|\nabla_hu(t)\|_{H^2(\mathbb R^3)}^2+
\kappa\|\partial_3\theta(t)\|_{H^2(\mathbb R^3)}^2\right)\,dt
\le C\varepsilon^2.
\label{main-bound}
\end{align}
\end{theorem}
\begin{remark}
Compared with the periodic stability result
in~\cite{WuZhang2021}, Theorem~\ref{main} establishes
global stability in $\mathbb R^3$ without any symmetry
assumptions, while retaining the same $H^2$ regularity. The main technical contribution is a space--time estimate
for the horizontally divergence-free component in the
classical horizontal Helmholtz decomposition.
Together with vertical integration by parts for the
gradient component, this estimate controls the time
integrals of the highest-order temperature transport
terms using only the $H^2$ energy and the available
dissipation. The theorem therefore resolves the whole-space stability
problem raised in~\cite{WuZhang2021}.
\end{remark}
\begin{remark}
The equality of the two horizontal viscosity coefficients
is not essential. Theorem~\ref{main} also holds with
\[
\nu\Delta_hu
\quad\text{replaced by}\quad
\nu_1\partial_{11}u+\nu_2\partial_{22}u,
\qquad \nu_1,\nu_2>0.
\]
Indeed, this operator commutes with the horizontal
Leray projection, and
\[
\nu_1\xi_1^2+\nu_2\xi_2^2
\ge \min\{\nu_1,\nu_2\}|\xi_h|^2,
\qquad \xi_h=(\xi_1,\xi_2)\in\mathbb R^2.
\]
Thus the energy and horizontal heat estimates remain
valid, with the velocity dissipation in
\eqref{main-bound} replaced by
\[
\nu_1\|\partial_1u\|_{H^2(\mathbb R^3)}^2
+\nu_2\|\partial_2u\|_{H^2(\mathbb R^3)}^2.
\]
The constants $\varepsilon_0$ and $C$ then depend on
$\nu_1$, $\nu_2$, and $\kappa$.
\end{remark}
\begin{remark}
Theorem~\ref{main} establishes global $H^2$ stability,
but does not provide quantitative decay rates. In~\cite[Theorem~1.2]{WuZhang2021}, the authors established exponential
decay of the oscillatory part in $H^1$ for small
$H^3$ data satisfying the parity conditions, after
adding vertical velocity dissipation:
\[
\nu\Delta_hu
\quad\longrightarrow\quad
\nu\Delta u,
\qquad
\kappa\partial_{33}\theta
\quad\text{unchanged}.
\]
The additional viscosity and the vertical Poincar\'e
inequality provide the damping used in that argument.
For \eqref{system} in $\mathbb R^3$, neither this
additional viscosity nor the periodic Poincar\'e
inequality is available.  The quantitative decay problem for \eqref{system} requires further estimates and will
be studied in our forthcoming work.
\end{remark}

Next, we outline the main ideas behind the proof of Theorem~\ref{main}.
\subsection{Strategy of the proof}\label{1.4}
The proof of global stability relies on the energy method.
The main difficulty is to control the time integrals of
the highest-order nonlinear terms in the
absence of vertical viscosity and horizontal thermal
diffusion. To illustrate this difficulty, consider
the representative term
\begin{align}\label{A}
\int_{\mathbb R^3}
(\partial_{11}u_h\cdot\nabla_h\theta)\partial_{11}\theta\,dx,
\end{align}
where $u_h:=(u_1,u_2)$.
A classical energy estimate based on H\"older's and
Gagliardo--Nirenberg inequalities, followed by
the Cauchy--Schwarz inequality in time, yields
\[
\begin{aligned}
&\int_0^T
\left|
\int_{\mathbb R^3}
(\partial_{11}u_h\cdot\nabla_h\theta)
\partial_{11}\theta\,dx
\right|\,dt
\le
CT^{\frac{1}{2}}
\sup_{0\le t\le T}\|\theta(t)\|_{H^2(\mathbb R^3)}^2
\left(
\int_0^T\|\nabla_hu(t)\|_{H^2(\mathbb R^3)}^2\,dt
\right)^{\frac{1}{2}}.
\end{aligned}
\]
Unfortunately, the factor $T^{\frac{1}{2}}$ prevents this estimate from
yielding a bound uniform in time.
In the periodic doimain $\Omega$~\cite{WuZhang2021}, symmetry and the vertical Poincar\'e inequality allow the time integral of this term to be controlled by $C\|\theta\|_{L^\infty(0,T;H^2(\Omega))}
\allowbreak\|\nabla_hu\|_{L^2(0,T;H^2(\Omega))}
\allowbreak\|\partial_3\theta\|_{L^2(0,T;H^2(\Omega))}$, with \(C\) independent of \(T\).
However, this Poincar\'e inequality is unavailable on
$\mathbb R^3$.

To control the time integral of \eqref{A} using the
available energy and dissipation without a
time-dependent loss in $\mathbb R^3$, we exploit the horizontal
Helmholtz decomposition
\[
u_h=\mathbb P_hu_h
+\partial_3\nabla_h(-\Delta_h)^{-1}u_3,
\qquad
\mathbb P_h
=\mathrm{Id}-\nabla_h\Delta_h^{-1}\nabla_h\cdot,
\]
where $\mathrm{Id}$ denotes the identity operator
and $\mathbb P_h$ is the horizontal Leray projection.
This decomposition and the associated heat evolution
of $\mathbb P_hu_h$ also appear in~\cite{FujiiLi2026}.
The two components are treated according to their
different structures.
\begin{itemize}[leftmargin=*,itemsep=4pt,topsep=4pt,parsep=0pt]
\item[$\bullet$]
For the component $\mathbb P_hu_h$, applying \(\mathbb P_h\) to the horizontal velocity equation gives
\[
\partial_t\mathbb P_hu_h
-\nu\Delta_h\mathbb P_hu_h
=-\mathbb P_h(u\cdot\nabla u_h).
\]
The key technical contribution is the nonlinear space--time
estimate in Proposition~\ref{heat}. Its proof combines the
horizontal frequency-sum product estimate in
Lemma~\ref{dyadic-product} with vertical interpolation and
incompressibility to bound the nonlinear source using only
the $H^2$ velocity energy and horizontal dissipation.
More precisely, the weighted low- and high-frequency sums
of $u\cdot\nabla u_h$ are bounded by
$C\|u\|_{H^2}^{\frac12}
\|\nabla_hu\|_{H^2}^{\frac32}$;
see \eqref{eq:nonlinear-mixed-frequency}.
In particular, the identity
$\partial_3u_3=-\nabla_h\cdot u_h$
is used to estimate $u_3\partial_3u_h$.
Combining the resulting $L^{\frac43}(0,T)$ bound
with a dyadic time-convolution argument adapted from~\cite[Proposition~3.1]{ArsenioGallagher2020}
and the initial-data estimate yields
\begin{align}\label{B}
&\left\|
\sum_{j\le0}2^{2j}
\|\Delta_j^h\mathbb P_hu_h\|_{L^2(\mathbb R^3)}
+\sum_{j>0}2^{3j}
\|\Delta_j^h\mathbb P_hu_h\|_{L^2(\mathbb R^3)}
\right\|_{L^{\frac{4}{3}}(0,T)}\notag\\
\le{}&
C\|u_0\|_{H^2(\mathbb R^3)}
+C\|u\|_{L^\infty(0,T;H^2(\mathbb R^3))}^{\frac{1}{2}}
\|\nabla_hu\|_{L^2(0,T;H^2(\mathbb R^3))}^{\frac{3}{2}},
\end{align}
where $\Delta_j^h$ denotes the $j$th homogeneous
horizontal Littlewood--Paley block and $C$ is
independent of $T$. Horizontal frequency localization and vertical interpolation,
followed by H\"older's inequality in time with exponents
$\frac43$ and $4$, bound the time integral of this contribution
by the product of the $L^{\frac{4}{3}}(0,T)$ norm
on the left-hand side of \eqref{B} and
\[
C\|\theta\|_{L^\infty(0,T;H^2(\mathbb R^3))}^{\frac32}
\|\partial_3\theta\|_{L^2(0,T;H^2(\mathbb R^3))}^{\frac12}.
\]
This yields the required time-integrated bound for the
$\mathbb P_hu_h$ contribution, with a constant independent
of $T$.

\item[$\bullet$]
For the component
$\partial_3\nabla_h(-\Delta_h)^{-1}u_3$, incompressibility and
integration by parts in $x_3$ transfer a vertical
derivative to the temperature factors. The resulting
contribution is bounded by
$C\|\theta\|_{H^2}\|\nabla_hu\|_{H^2}
\|\partial_3\theta\|_{H^2}$,
whose time integral is controlled by pairing the two
dissipation factors in $L^2(0,T)$.
\end{itemize}
Together, the two estimates control the highest-order
temperature transport terms using only the $H^2$
energy and the available dissipation, with constants
independent of $T$. Combined with the estimates for
the remaining nonlinear terms, they close the global
$H^2$ energy argument for sufficiently small initial
data. The detailed estimates are given in
Section~\ref{sec:proof}.

{\bf Organization of the paper.} The remainder of this paper is organized as follows.
Section~\ref{sec:prelim} collects the analytic inequalities.
Section~\ref{sec:proof} proves Theorem~\ref{main}.
After introducing the Fourier-truncated equations, we derive
and close the $H^2$ energy estimates uniformly for the approximate
solutions in Subsection~\ref{sec:apriori}.
Proposition~\ref{heat}, which provides the space--time estimate
needed to close the energy argument, is proved in
Subsection~\ref{sec:apriori}.
Passage to the limit and strong continuity in $H^2$ are
established in Subsection~\ref{sec:construction}.
Uniqueness is proved in Subsection~\ref{sec:uniqueness}.
The proof of Lemma~\ref{dyadic-product} is given in
Appendix~\ref{app:dyadic-product-proof}.
\section{Preliminaries}\label{sec:prelim}
In this section, we first introduce the notation and definitions,
and then collect the estimates used in the proof. Throughout this paper, $C$ denotes a positive constant that
may change from line to line. Unless otherwise stated,
$C$ may depend on $\nu$ and $\kappa$, but is independent
of time and the approximation parameters. For $1\le p_1,p_2,p_3<\infty$, we define the mixed norms as
\[
\|f\|_{L^{p_3}_{x_3}(\mathbb R)L^{p_2}_{x_2}(\mathbb R)L^{p_1}_{x_1}(\mathbb R)}
\mathrel{\coloneqq}
\left(
\int_{\mathbb R}
\left(
\int_{\mathbb R}
\left(
\int_{\mathbb R}
|f(x_1,x_2,x_3)|^{p_1}\,dx_1
\right)^{\frac{p_2}{p_1}}
dx_2
\right)^{\frac{p_3}{p_2}}
dx_3
\right)^{\frac{1}{p_3}}.
\]
When $p_i=\infty$, the corresponding norm in $x_i$
is understood as the essential supremum.
We denote by $\widehat f$ the unitary Fourier transform of $f$,
with variables $\xi\coloneqq(\xi_1,\xi_2,\xi_3)$ and
$\xi_h\coloneqq(\xi_1,\xi_2)$.
Let $\varphi$ be a smooth radial function supported in
$\{\frac{3}{4}\le|\xi_h|\le\frac{8}{3}\}$ such that
\begin{align*}
\sum_{j\in\mathbb Z}\varphi(2^{-j}\xi_h)=1,
\qquad \xi_h\ne0.
\end{align*}
Define the horizontal frequency projections and fractional derivatives by
\begin{align*}
\widehat{\Delta_j^h f}(\xi)
&\coloneqq\varphi(2^{-j}\xi_h)\widehat f(\xi),
&&j\in\mathbb Z,\\
\widehat{\Lambda_h^r f}(\xi)
&\coloneqq|\xi_h|^r\widehat f(\xi),
&&r>0,
\end{align*}
and set \(\Lambda_h^0\coloneqq\mathrm{Id}\).

We begin with Minkowski's inequality for mixed norms.
\begin{lemma}[Minkowski's inequality~\cite{GreySinnamon2016}]\label{lem:minkowski}
Let $f=f(x,y)$, with $x\in\mathbb R^m$ and $y\in\mathbb R^n$,
be a measurable function on $\mathbb R^m\times\mathbb R^n$.
For all $1\le p\le q\le\infty$, we have
\[
\bigl\|\|f\|_{L_x^p(\mathbb R^m)}\bigr\|_{L_y^q(\mathbb R^n)}
\le
\bigl\|\|f\|_{L_y^q(\mathbb R^n)}\bigr\|_{L_x^p(\mathbb R^m)}.
\]
\end{lemma}

We also recall the classical Gagliardo--Nirenberg interpolation
inequality.
\begin{lemma}[Gagliardo--Nirenberg interpolation inequality~\cite{Nirenberg1959}]
\label{lem:GN}
Let $n\ge1$, and let $m,j$ be integers satisfying $0\le j<m$.
Suppose that
$
1\le q<\infty, 1<r<\infty,
1\le p\le\infty, \frac{j}{m}\le\alpha\le1
$,
and
\[
\frac{1}{p}
=\frac{j}{n}
+\alpha\left(\frac{1}{r}-\frac{m}{n}\right)
+\frac{1-\alpha}{q}.
\]
If $\alpha=1$, assume in addition that $m-j<\frac{n}{r}$.
Then, for every
$f\in L^q(\mathbb R^n)\cap W^{m,r}(\mathbb R^n)$,
\[
\|\nabla^jf\|_{L^p(\mathbb R^n)}
\le C\|f\|_{L^q(\mathbb R^n)}^{1-\alpha}
       \|\nabla^mf\|_{L^r(\mathbb R^n)}^{\alpha},
\]
where $\nabla^0f=f$ and $C$ depends only on
$n,m,j,q,r$ and $\alpha$.
\end{lemma}

To interpolate between derivative orders, we recall the following
standard Sobolev interpolation inequality.

\begin{lemma}[Sobolev interpolation inequality~\cite{BCD2011}]
\label{lem:sobolev-interpolation}
Let $0\le s_0<s<s_1$. Then
\[
\|f\|_{H^s(\mathbb R^3)}
\le C
\|f\|_{H^{s_0}(\mathbb R^3)}
^{\frac{s_1-s}{s_1-s_0}}
\|f\|_{H^{s_1}(\mathbb R^3)}
^{\frac{s-s_0}{s_1-s_0}},
\]
provided that the norms on the right are finite.
The same interpolation inequality holds with each norm
$\|f\|_{H^\sigma(\mathbb R^3)}$ replaced by
$\|\Lambda_h^\sigma f\|_{L^2(\mathbb R^3)}$.
\end{lemma}

Lemmas~\ref{lem:minkowski} and~\ref{lem:GN} yield the following
interpolation estimates, which will be used to estimate the nonlinear terms.
\begin{lemma}\label{directional}
The following estimates hold whenever the norms on the right are finite.
\begin{enumerate}[label=\textnormal{(\roman*)},align=left,
leftmargin=2.8em,labelwidth=2em,labelsep=.5em,itemsep=.6em]
\item
For $f,\partial_3f\in L^2(\mathbb R^3)$,
\begin{align*}
\|f\|_{L^\infty_{x_3}(\mathbb R)L^2_{x_h}(\mathbb R^2)}
&\le C\|f\|_{L^2(\mathbb R^3)}^{\frac{1}{2}}
       \|\partial_3f\|_{L^2(\mathbb R^3)}^{\frac{1}{2}},\\
\|f\|_{L^4_{x_3}(\mathbb R)L^2_{x_h}(\mathbb R^2)}
&\le C\|f\|_{L^2(\mathbb R^3)}^{\frac{3}{4}}
       \|\partial_3f\|_{L^2(\mathbb R^3)}^{\frac{1}{4}}.
\end{align*}

\item For $f\in H^2(\R^3)$,
\begin{align*}
\|f\|_{L^\infty(\mathbb R^3)}
\le C\|\nabla f\|_{L^2(\mathbb R^3)}^{\frac{1}{2}}\|\nabla^2f\|_{L^2(\mathbb R^3)}^{\frac{1}{2}}.
\end{align*}
\end{enumerate}
\end{lemma}
\begin{proof}
For (i), Lemmas~\ref{lem:minkowski} and~\ref{lem:GN},
followed by H\"older's inequality, give
\begin{align*}
\|f\|_{L^\infty_{x_3}(\mathbb R)L^2_{x_h}(\mathbb R^2)}
&\le
\|f\|_{L^2_{x_h}(\mathbb R^2)L^\infty_{x_3}(\mathbb R)}\\
&\le C\left(\int_{\mathbb R^2}
\|f(x_h,\cdot)\|_{L^2_{x_3}(\mathbb R)}
\|\partial_3f(x_h,\cdot)\|_{L^2_{x_3}(\mathbb R)}
\,dx_h\right)^{\frac{1}{2}}\\
&\le C\|f\|_{L^2(\mathbb R^3)}^{\frac{1}{2}}
       \|\partial_3f\|_{L^2(\mathbb R^3)}^{\frac{1}{2}}.
\end{align*}
Interpolation then yields
\begin{align*}
\|f\|_{L^4_{x_3}(\mathbb R)L^2_{x_h}(\mathbb R^2)}
&\le \|f\|_{L^2(\mathbb R^3)}^{\frac{1}{2}}
       \|f\|_{L^\infty_{x_3}(\mathbb R)L^2_{x_h}(\mathbb R^2)}
       ^{\frac{1}{2}}\\
&\le C\|f\|_{L^2(\mathbb R^3)}^{\frac{3}{4}}
       \|\partial_3f\|_{L^2(\mathbb R^3)}^{\frac{1}{4}}.
\end{align*}
Part (ii) follows from Lemma~\ref{lem:GN} and the Sobolev
inequality $\|f\|_{L^6(\mathbb R^3)}
\le C\|\nabla f\|_{L^2(\mathbb R^3)}$.
\end{proof}
We next collect three estimates for triple products.
\begin{lemma}\label{second-order-products}
Let \(f,g,h\in L^2(\mathbb R^3)\). The following estimates hold whenever the norms on the right-hand sides are finite.
\begin{enumerate}[label=\textnormal{(\roman*)},align=left,
leftmargin=2.8em,labelwidth=2em,labelsep=.5em,itemsep=.6em]

\item One has
\begin{align*}
&\int_{\R^3}|fgh|\,dx
\le{} C\|f\|_{L^2(\mathbb R^3)}^{\frac{1}{2}}\|\partial_1f\|_{L^2(\mathbb R^3)}^{\frac{1}{2}}
\|g\|_{L^2(\mathbb R^3)}^{\frac{1}{2}}\|\partial_2g\|_{L^2(\mathbb R^3)}^{\frac{1}{2}}\|h\|_{L^2(\mathbb R^3)}^{\frac{1}{2}}\|\partial_3h\|_{L^2(\mathbb R^3)}^{\frac{1}{2}}.
\end{align*}
The same estimate holds after permuting the coordinate directions.

\item One has
\begin{equation}\label{eq:product-632}
\left|\int_{\mathbb R^3}fgh\,dx\right|
\le C\|\nabla f\|_{L^2(\mathbb R^3)}
\|g\|_{L^2(\mathbb R^3)}^{\frac12}\|\nabla g\|_{L^2(\mathbb R^3)}^{\frac12}
\|h\|_{L^2(\mathbb R^3)}.
\end{equation}

\item If the horizontal Fourier support of $f$ is contained
in $\{\xi:|\xi_h|\le c_0 2^j\}$ for some $j\in\mathbb Z$
and a fixed $c_0>0$, then
\begin{equation}\label{eq:product-band}
\left|\int_{\mathbb R^3}fgh\,dx\right|
\le C2^j\|f\|_{L^2(\mathbb R^3)}
\|g\|_{L^2(\mathbb R^3)}^{\frac34}\|\partial_3g\|_{L^2(\mathbb R^3)}^{\frac14}
\|h\|_{L^2(\mathbb R^3)}^{\frac34}\|\partial_3h\|_{L^2(\mathbb R^3)}^{\frac14},
\end{equation}
where $C$ depends only on $c_0$.
\end{enumerate}
\end{lemma}
\begin{proof}
Part (i) is the first estimate in~\cite[Lemma~4.1]{JiYanWu2022}.
For later use, we also record the mixed-norm bound obtained
from H\"older's inequality:
\begin{align*}
\int_{\R^3}|fgh|\,dx
\le& C
\|f\|_{L^2_{x_3}(\mathbb R)L^2_{x_2}(\mathbb R)L^\infty_{x_1}(\mathbb R)}
\|g\|_{L^2_{x_3}(\mathbb R)L^\infty_{x_2}(\mathbb R)L^2_{x_1}(\mathbb R)}
\|h\|_{L^\infty_{x_3}(\mathbb R)L^2_{x_h}(\mathbb R^2)}
\\
\le& C
\|f\|_{L^2(\mathbb R^3)}^{\frac{1}{2}}
\|\partial_1 f\|_{L^2(\mathbb R^3)}^{\frac{1}{2}}
\|g\|_{L^2(\mathbb R^3)}^{\frac{1}{2}}
\|\partial_2 g\|_{L^2(\mathbb R^3)}^{\frac{1}{2}}
\|h\|_{L^2(\mathbb R^3)}^{\frac{1}{2}}
\|\partial_3 h\|_{L^2(\mathbb R^3)}^{\frac{1}{2}}.
\end{align*}
For (ii), H\"older's inequality and Lemma~\ref{lem:GN} give
\begin{align*}
\left|\int_{\R^3}fgh\,dx\right|
&\le
\|f\|_{L^6(\mathbb R^3)}
\|g\|_{L^3(\mathbb R^3)}
\|h\|_{L^2(\mathbb R^3)}\\
&\le
\|f\|_{L^6(\mathbb R^3)}
\|g\|_{L^2(\mathbb R^3)}^{\frac{1}{2}}
\|g\|_{L^6(\mathbb R^3)}^{\frac{1}{2}}
\|h\|_{L^2(\mathbb R^3)}\\
&\le C
\|\nabla f\|_{L^2(\mathbb R^3)}
\|g\|_{L^2(\mathbb R^3)}^{\frac{1}{2}}
\|\nabla g\|_{L^2(\mathbb R^3)}^{\frac{1}{2}}
\|h\|_{L^2(\mathbb R^3)}.
\end{align*}

For (iii), the horizontal support assumption and Bernstein's
inequality imply
\[
\|f\|_{L^2_{x_3}(\mathbb R)L^\infty_{x_h}(\mathbb R^2)}
\le C2^j\|f\|_{L^2(\mathbb R^3)}.
\]
Apply H\"older's inequality and Lemma~\ref{directional}(i):
\begin{align*}
\left|\int_{\R^3}fgh\,dx\right|
&\le
\|f\|_{L^2_{x_3}(\mathbb R)L^\infty_{x_h}(\mathbb R^2)}
\|g\|_{L^4_{x_3}(\mathbb R)L^2_{x_h}(\mathbb R^2)}
\|h\|_{L^4_{x_3}(\mathbb R)L^2_{x_h}(\mathbb R^2)}\\
&\le C2^j
\|f\|_{L^2(\mathbb R^3)}
\|g\|_{L^4_{x_3}(\mathbb R)L^2_{x_h}(\mathbb R^2)}
\|h\|_{L^4_{x_3}(\mathbb R)L^2_{x_h}(\mathbb R^2)}\\
&\le C2^j
\|f\|_{L^2(\mathbb R^3)}
\|g\|_{L^2(\mathbb R^3)}^{\frac{3}{4}}
\|\partial_3g\|_{L^2(\mathbb R^3)}^{\frac{1}{4}}
\|h\|_{L^2(\mathbb R^3)}^{\frac{3}{4}}
\|\partial_3h\|_{L^2(\mathbb R^3)}^{\frac{1}{4}}.\qedhere
\end{align*}
\end{proof}
Finally, we state a product estimate for horizontal frequency sums,
which will be used in the proof of Proposition~\ref{heat}.
\begin{lemma}\label{dyadic-product}
Let $r\in\{0,1\}$ and $f,g\in L^2(\R^3)$.
If the right-hand side below is finite, then
\begin{align}
\sum_j2^{rj}\|\Delta_j^h(fg)\|_{L^2(\mathbb R^3)}\le{}& C\left(\sum_j2^j
 \|\Delta_j^hf\|_{L^\infty_{x_3}(\mathbb R)L^2_{x_h}(\mathbb R^2)}^2\right)^{\frac{1}{2}}
 \|\Lambda_h^{r+\frac{1}{2}}g\|_{L^2(\mathbb R^3)}\notag\\
&+C\left(\sum_j2^{(2r+1)j}
 \|\Delta_j^hf\|_{L^\infty_{x_3}(\mathbb R)L^2_{x_h}(\mathbb R^2)}^2\right)^{\frac{1}{2}}
 \|\Lambda_h^{\frac{1}{2}}g\|_{L^2(\mathbb R^3)}.
\label{eq:weighted-product}
\end{align}
The constant can be chosen uniformly for $r=0,1$ and depends
only on the dyadic partition.
\end{lemma}
The proof is given in Appendix~\ref{app:dyadic-product-proof}.

\section{Proof of Theorem~\ref{main}}\label{sec:proof}
We first construct approximate solutions by Fourier truncation,
following the standard regularization approach
(see, e.g.,~\cite[Section~3.2]{MajdaBertozzi2002}).
For each integer \(N \geq 1\), let \(J_N\) be the orthogonal Fourier projection onto \(\{\xi \in \mathbb{R}^3 : |\xi| \leq N\}\). Consider
\begin{equation}\label{eq:approximate-system}
\begin{cases}
\partial_tu_N+J_N\mathbb P(u_N\cdot\nabla u_N)
=\nu\Delta_hu_N+\mathbb P(\theta_Ne_3),\\
\partial_t\theta_N+J_N(u_N\cdot\nabla\theta_N)+(u_N)_3
=\kappa\partial_{33}\theta_N,\\
(u_N,\theta_N)|_{t=0}=(J_Nu_0,J_N\theta_0),
\end{cases}
\end{equation}
where \(\mathbb{P}\) is the Leray projection.
The equations preserve the range of $J_N$ and the condition
$\nabla\cdot u_N=0$. Standard ODE theory on the band-limited \(L^{2}\) space guarantees a local solution. Since \(J_{N}\) is self-adjoint and \(J_{N}(u_{N},\theta_{N}) = (u_{N},\theta_{N})\), the solution satisfies
\[
\frac12\frac{d}{dt}
\left(\|u_N\|_{L^2(\mathbb R^3)}^2+\|\theta_N\|_{L^2(\mathbb R^3)}^2\right)
+\nu\|\nabla_hu_N\|_{L^2(\mathbb R^3)}^2
+\kappa\|\partial_3\theta_N\|_{L^2(\mathbb R^3)}^2=0.
\]
This identity, together with the band-limited Bernstein's inequalities, prevents finite-time blow-up for each fixed \(N\).

The a priori estimates below also hold for the approximate
solutions $(u_N,\theta_N)$, with constants independent of $N$.
Indeed, self-adjointness and commutation with spatial derivatives
allow $J_N$ to be removed from the energy identities, while
commutation with $\mathbb P_h$ and $\Delta_j^h$ and $L^2$ contractivity
preserve the horizontal heat estimates.
In particular, applying $\mathbb P_h$ to the horizontal components
of the velocity equation yields
\[
\partial_t\mathbb P_h(u_N)_h-\nu\Delta_h\mathbb P_h(u_N)_h
=-J_N\mathbb P_h(u_N\cdot\nabla(u_N)_h).
\]
After closing the uniform energy bound, we pass to the limit
as $N\to\infty$ to obtain a solution of the original system
and then establish its strong time continuity in $H^2$.

Define
\begin{align*}
E(t)\mathrel{\coloneqq}{}&\sup_{0\le\tau\le t}
\left(\|u(\tau)\|_{H^2(\mathbb R^3)}^2+\|\theta(\tau)\|_{H^2(\mathbb R^3)}^2\right)\\
&+\nu\int_0^t\|\nabla_hu(\tau)\|_{H^2(\mathbb R^3)}^2\,d\tau
+\kappa\int_0^t\|\partial_3\theta(\tau)\|_{H^2(\mathbb R^3)}^2\,d\tau.
\end{align*}
Our aim is to establish the a priori estimate
\[
E(t)\le C_0E(0)+C_1\bigl(E(t)^{\frac{3}{2}}+E(t)^2\bigr)
\]
and then close the estimate by a continuity argument for
sufficiently small initial data.

\subsection{\texorpdfstring{{A priori $H^2$ estimates}}{A priori H2 estimates}}\label{sec:apriori}
The Fourier weights satisfy
\[
1+\sum_{i=1}^3\xi_i^4
\asymp (1+|\xi|^2)^2.
\]
Hence, by Plancherel's theorem,
\[
\|(u,\theta)\|_{H^2(\mathbb R^3)}^2
\asymp
\|(u,\theta)\|_{L^2(\mathbb R^3)}^2
+\sum_{i=1}^3
\|\partial_i^2(u,\theta)\|_{L^2(\mathbb R^3)}^2,
\]
where $\asymp$ denotes equivalence up to positive constants.
Multiplying the Fourier weights by $|\xi_h|^2$ or $\xi_3^2$
gives the corresponding equivalences for
$\|\nabla_hu\|_{H^2(\mathbb R^3)}^2$ and
$\|\partial_3\theta\|_{H^2(\mathbb R^3)}^2$.
Thus, the $L^2$ estimates and the estimates for the three
pure second derivatives control the full $H^2$ energy
and the associated dissipation.
Multiplying the equations in \eqref{system} by $u$ and $\theta$,
integrating over $\R^3$, and using $\nabla\cdot u=0$, we obtain
\begin{align*}
&\|u(t)\|_{L^2(\mathbb R^3)}^2+\|\theta(t)\|_{L^2(\mathbb R^3)}^2+2\int_0^t\left(\nu\|\nabla_hu(\tau)\|_{L^2(\mathbb R^3)}^2
+\kappa\|\partial_3\theta(\tau)\|_{L^2(\mathbb R^3)}^2\right)\,d\tau
\\
={}&\|u_0\|_{L^2(\mathbb R^3)}^2+\|\theta_0\|_{L^2(\mathbb R^3)}^2.
\end{align*}

We next estimate the $\dot H^2$ norms. Applying $\partial_i^2$,
$i=1,2,3$, to the equations and taking the $L^2$ inner products
with $\partial_i^2u$ and $\partial_i^2\theta$, respectively,
we sum over $i$ to obtain
\begin{align}
&\frac{1}{2}\frac{d}{dt}
\sum_{i=1}^3\bigl(\|\partial_i^2u\|_{L^2(\mathbb R^3)}^2
+\|\partial_i^2\theta\|_{L^2(\mathbb R^3)}^2\bigr)+\nu\sum_{i=1}^3\|\nabla_h\partial_i^2u\|_{L^2(\mathbb R^3)}^2
+\kappa\sum_{i=1}^3\|\partial_3\partial_i^2\theta\|_{L^2(\mathbb R^3)}^2\notag\\
\mathrel{{=}}&I_1+I_2+I_3+I_4+I_5+I_6+I_7+I_8,
\label{energy-identity}
\end{align}
where
\begin{align*}
I_1&\mathrel{{\coloneqq}}-2\sum_{i=1}^3\int_{\mathbb R^3}
\bigl((\partial_i u\cdot\nabla)\partial_i u\bigr)
\cdot\partial_i^2u\,dx,
\\
I_2&\mathrel{{\coloneqq}}-\sum_{i=1}^3\int_{\mathbb R^3}
\bigl((\partial_i^2u\cdot\nabla)u\bigr)
\cdot\partial_i^2u\,dx,
\\
I_3&\mathrel{{\coloneqq}}-2\sum_{i=1}^3\int_{\mathbb R^3}
\bigl((\partial_i u\cdot\nabla)\partial_i\theta\bigr)
\partial_i^2\theta\,dx,
\\
I_4&\mathrel{{\coloneqq}}-\sum_{i=1}^3\int_{\mathbb R^3}
\bigl((\partial_i^2u\cdot\nabla)\theta\bigr)
\partial_i^2\theta\,dx,
\\
I_5&\mathrel{{\coloneqq}}-\sum_{i=1}^3\int_{\mathbb R^3}
(u\cdot\nabla\partial_i^2u)\cdot\partial_i^2u\,dx,
\\
I_6&\mathrel{{\coloneqq}}-\sum_{i=1}^3\int_{\mathbb R^3}
(u\cdot\nabla\partial_i^2\theta)\partial_i^2\theta\,dx,
\\
I_7&\mathrel{{\coloneqq}}-\sum_{i=1}^3\int_{\mathbb R^3}
\nabla\partial_i^2p\cdot\partial_i^2u\,dx,
\\
I_8&\mathrel{{\coloneqq}}\sum_{i=1}^3\int_{\mathbb R^3}
\partial_i^2\theta\,e_3\cdot\partial_i^2u\,dx
-\sum_{i=1}^3\int_{\mathbb R^3}
\partial_i^2u_3\,\partial_i^2\theta\,dx.
\end{align*}
Using $\nabla\cdot u=0$ and integrating by parts, we obtain
\begin{align*}
&I_5=-\sum_{i=1}^3\int_{\mathbb R^3}
(u\cdot\nabla\partial_i^2u)\cdot\partial_i^2u\,dx
=\rev{-}\sum_{i=1}^3\frac{1}{2}\int_{\R^3}u\cdot\nabla|\partial_i^2u|^2\,dx=0,\\
&I_6=-\sum_{i=1}^3\int_{\mathbb R^3}
(u\cdot\nabla\partial_i^2\theta)\partial_i^2\theta\,dx=\rev{-}\sum_{i=1}^3\frac{1}{2}\int_{\R^3}u\cdot\nabla|\partial_i^2\theta|^2\,dx=0,\\
&I_7=-\sum_{i=1}^3\int_{\R^3}\nabla\partial_i^2p\cdot\partial_i^2u\,dx=0.
\end{align*}
The two linear coupling terms in $I_8$ cancel, giving
\begin{align*}
I_8=\sum_{i=1}^3\left(\int_{\mathbb R^3}
\partial_i^2\theta\,e_3\cdot\partial_i^2u\,dx
-\int_{\mathbb R^3}
\partial_i^2u_3\,\partial_i^2\theta\,dx\right)=0.
\end{align*}

We next estimate $I_1$, $I_2$, $I_3$ and $I_4$.

{\bf{Estimates of \texorpdfstring{$I_1$ and $I_2$}{I1 and I2}.} }We further decompose \(I_1\) and \(I_2\) as follows:
\begin{align*}
I_1={}&-2\sum_{i=1}^2\int_{\R^3}
\bigl((\partial_i u\cdot\nabla)\partial_i u\bigr)
\cdot\partial_i^2u\,dx
-2\int_{\R^3}
\bigl((\partial_3u_h\cdot\nabla_h)\partial_3u\bigr)
\cdot\partial_3^2u\,dx\\
&-2\int_{\R^3}(\partial_3u_3)|\partial_3^2u|^2\,dx\\
\mathrel{:=}&{}I_{11}+I_{12}+I_{13},\\[4pt]
I_2={}&-\sum_{i=1}^2\int_{\R^3}
\bigl((\partial_i^2u\cdot\nabla)u\bigr)\cdot\partial_i^2u\,dx
-\int_{\R^3}
\bigl((\partial_3^2u_h\cdot\nabla_h)u\bigr)\cdot\partial_3^2u\,dx\\
&-\int_{\R^3}(\partial_3^2u_3)\partial_3u\cdot\partial_3^2u\,dx\\
\mathrel{:=}&{}I_{21}+I_{22}+I_{23}.
\end{align*}
By H\"older's inequality, Lemma~\ref{directional}(ii),
and \eqref{eq:product-632}, we have
\begin{align*}
|I_{11}|
&\mathrel{{=}}{2\left|\sum_{i=1}^2\int_{\R^3}\bigl((\partial_i u\cdot\nabla)\partial_i u\bigr)\cdot\partial_i^2u\,dx\right|}\\
&\le 2\sum_{i=1}^2
\|\partial_i u\|_{L^\infty(\mathbb R^3)}
\|\nabla\partial_i u\|_{L^2(\mathbb R^3)}\|\partial_i^2u\|_{L^2(\mathbb R^3)}\\
&\le C\sum_{i=1}^2
\|\partial_i u\|_{H^2(\mathbb R^3)}
\|\nabla\partial_i u\|_{L^2(\mathbb R^3)}\|\partial_i^2u\|_{L^2(\mathbb R^3)}\\
&\le C\|u\|_{H^2(\mathbb R^3)}\|\nabla_hu\|_{H^2(\mathbb R^3)}^2
\end{align*}
and
\begin{align*}
|I_{21}|
&\mathrel{=}{\left|\sum_{i=1}^2\int_{\R^3}\bigl((\partial_i^2u\cdot\nabla)u\bigr)\cdot\partial_i^2u\,dx\right|}\\
&\le C\sum_{i=1}^2
\|\partial_i^2u\|_{L^6(\mathbb R^3)}\|\nabla u\|_{L^3(\mathbb R^3)}\|\partial_i^2u\|_{L^2(\mathbb R^3)}\\
&\le C\sum_{i=1}^2\|\partial_i^2u\|_{L^6(\mathbb R^3)}
\|\nabla u\|_{L^2(\mathbb R^3)}^{\frac{1}{2}}\|\nabla u\|_{L^6(\mathbb R^3)}^{\frac{1}{2}}
\|\partial_i^2u\|_{L^2(\mathbb R^3)}\\
&\le C\sum_{i=1}^2
\|\nabla\partial_i^2u\|_{L^2(\mathbb R^3)}
\|\nabla u\|_{L^2(\mathbb R^3)}^{\frac{1}{2}}
\|\nabla^2u\|_{L^2(\mathbb R^3)}^{\frac{1}{2}}
\|\partial_i^2u\|_{L^2(\mathbb R^3)}\\
&\le C\|u\|_{H^2(\mathbb R^3)}\|\nabla_hu\|_{H^2(\mathbb R^3)}^2.
\end{align*}
{For $I_{12}$ and $I_{22}$, Lemma~\ref{second-order-products}(i) gives}
\begin{align*}
|I_{12}|
&\mathrel{{=}}{2\left|\int_{\R^3}\bigl((\partial_3u_h\cdot\nabla_h)\partial_3u\bigr)\cdot\partial_3^2u\,dx\right|}\\
&\le C\|\partial_3u_h\|_{L^2_{x_3}(\mathbb R)L^2_{x_2}(\mathbb R)L^\infty_{x_1}(\mathbb R)}
\|\nabla_h\partial_3u\|_{L^\infty_{x_3}(\mathbb R)L^2_{x_h}(\mathbb R^2)}
\|\partial_3^2u\|_{L^2_{x_3}(\mathbb R)L^\infty_{x_2}(\mathbb R)L^2_{x_1}(\mathbb R)}\\
&\le C\|\partial_3u_h\|_{L^2(\mathbb R^3)}^{\frac{1}{2}}
\|\partial_1\partial_3u_h\|_{L^2(\mathbb R^3)}^{\frac{1}{2}}
\|\nabla_h\partial_3u\|_{L^2(\mathbb R^3)}^{\frac{1}{2}}
\|\nabla_h\partial_3^2u\|_{L^2(\mathbb R^3)}^{\frac{1}{2}}\|\partial_3^2u\|_{L^2(\mathbb R^3)}^{\frac{1}{2}}
\|\partial_2\partial_3^2u\|_{L^2(\mathbb R^3)}^{\frac{1}{2}}\\
&\le C\|u\|_{H^2(\mathbb R^3)}\|\nabla_hu\|_{H^2(\mathbb R^3)}^2,\\[4pt]
|I_{22}|
&\mathrel{{=}}{\left|\int_{\R^3}\bigl((\partial_3^2u_h\cdot\nabla_h)u\bigr)\cdot\partial_3^2u\,dx\right|}\\
&\le C\|\partial_3^2u_h\|_{L^2_{x_3}(\mathbb R)L^2_{x_2}(\mathbb R)L^\infty_{x_1}(\mathbb R)}
\|\nabla_hu\|_{L^\infty_{x_3}(\mathbb R)L^2_{x_h}(\mathbb R^2)}
\|\partial_3^2u\|_{L^2_{x_3}(\mathbb R)L^\infty_{x_2}(\mathbb R)L^2_{x_1}(\mathbb R)}\\
&\le C\|\partial_3^2u_h\|_{L^2(\mathbb R^3)}^{\frac{1}{2}}
\|\partial_1\partial_3^2u_h\|_{L^2(\mathbb R^3)}^{\frac{1}{2}}
\|\nabla_hu\|_{L^2(\mathbb R^3)}^{\frac{1}{2}}
\|\nabla_h\partial_3u\|_{L^2(\mathbb R^3)}^{\frac{1}{2}}\|\partial_3^2u\|_{L^2(\mathbb R^3)}^{\frac{1}{2}}
\|\partial_2\partial_3^2u\|_{L^2(\mathbb R^3)}^{\frac{1}{2}}\\
&\le C\|u\|_{H^2(\mathbb R^3)}\|\nabla_hu\|_{H^2(\mathbb R^3)}^2.
\end{align*}
For the remaining terms, the same estimates and the divergence-free condition \(\nabla\cdot u=0\) give
\begin{align*}
|I_{13}|
&\mathrel={2\left|\int_{\R^3}(\partial_3u_3)|\partial_3^2u|^2\,dx\right|}\\
&\le C\|\partial_3u_3\|_{L^\infty_{x_3}(\mathbb R)L^2_{x_h}(\mathbb R^2)}
\|\partial_3^2u\|_{L^2_{x_3}(\mathbb R)L^2_{x_2}(\mathbb R)L^\infty_{x_1}(\mathbb R)}
\|\partial_3^2u\|_{L^2_{x_3}(\mathbb R)L^\infty_{x_2}(\mathbb R)L^2_{x_1}(\mathbb R)}\\
&\le C\|\partial_3u_3\|_{L^2(\mathbb R^3)}^{\frac{1}{2}}
\|\partial_3^2u_3\|_{L^2(\mathbb R^3)}^{\frac{1}{2}}
\|\partial_3^2u\|_{L^2(\mathbb R^3)}
\|\partial_1\partial_3^2u\|_{L^2(\mathbb R^3)}^{\frac{1}{2}}
\|\partial_2\partial_3^2u\|_{L^2(\mathbb R^3)}^{\frac{1}{2}}\\
&\le C\|\nabla_hu_h\|_{L^2(\mathbb R^3)}^{\frac{1}{2}}
\|\nabla_h\partial_3u_h\|_{L^2(\mathbb R^3)}^{\frac{1}{2}}
\|\partial_3^2u\|_{L^2(\mathbb R^3)}
\|\partial_1\partial_3^2u\|_{L^2(\mathbb R^3)}^{\frac{1}{2}}
\|\partial_2\partial_3^2u\|_{L^2(\mathbb R^3)}^{\frac{1}{2}}\\
&\le C\|u\|_{H^2(\mathbb R^3)}\|\nabla_hu\|_{H^2(\mathbb R^3)}^2,
\end{align*}
and
\begin{align*}
|I_{23}|
&\mathrel={\left|\int_{\R^3}(\partial_3^2u_3)\partial_3u\cdot\partial_3^2u\,dx\right|}\\
&\le C\|\partial_3^2u_3\|_{L^\infty_{x_3}(\mathbb R)L^2_{x_h}(\mathbb R^2)}
\|\partial_3u\|_{L^2_{x_3}(\mathbb R)L^2_{x_2}(\mathbb R)L^\infty_{x_1}(\mathbb R)}
\|\partial_3^2u\|_{L^2_{x_3}(\mathbb R)L^\infty_{x_2}(\mathbb R)L^2_{x_1}(\mathbb R)}\\
&\le C\|\partial_3^2u_3\|_{L^2(\mathbb R^3)}^{\frac{1}{2}}
\|\partial_3^3u_3\|_{L^2(\mathbb R^3)}^{\frac{1}{2}}
\|\partial_3u\|_{L^2(\mathbb R^3)}^{\frac{1}{2}}
\|\partial_1\partial_3u\|_{L^2(\mathbb R^3)}^{\frac{1}{2}}
\times\|\partial_3^2u\|_{L^2(\mathbb R^3)}^{\frac{1}{2}}
\|\partial_2\partial_3^2u\|_{L^2(\mathbb R^3)}^{\frac{1}{2}}\\
&\le C\|\nabla_h\partial_3u_h\|_{L^2(\mathbb R^3)}^{\frac{1}{2}}
\|\nabla_h\partial_3^2u_h\|_{L^2(\mathbb R^3)}^{\frac{1}{2}}
\|\partial_3u\|_{L^2(\mathbb R^3)}^{\frac{1}{2}}
\|\partial_1\partial_3u\|_{L^2(\mathbb R^3)}^{\frac{1}{2}}\|\partial_3^2u\|_{L^2(\mathbb R^3)}^{\frac{1}{2}}
\|\partial_2\partial_3^2u\|_{L^2(\mathbb R^3)}^{\frac{1}{2}}\\
&\le C\|u\|_{H^2(\mathbb R^3)}\|\nabla_hu\|_{H^2(\mathbb R^3)}^2.
\end{align*}
Thus,
\begin{align}
|I_1|+|I_2|\le C\|u\|_{H^2(\mathbb R^3)}\|\nabla_hu\|_{H^2(\mathbb R^3)}^2.
\label{u-bound}
\end{align}

{\bf{Estimates of \texorpdfstring{$I_3$ and $I_4$}{I3 and I4}.}}
\begingroup
Recall that the horizontal Leray projection is defined by
\begin{align*}
\widehat{\Ph f_h}(\xi)
\mathrel{\coloneqq}\left(\mathrm{Id}-\frac{\xi_h\otimes\xi_h}{|\xi_h|^2}\right)\widehat f_h(\xi).
\end{align*}
Here $\mathrm{Id}$ is the $2\times2$ identity matrix.
The value of the multiplier on $\xi_h=0$ is immaterial for $L^2$ functions.
\endgroup

\rev{The decomposition}
$u_h=\mathbb P_hu_h+\partial_3\nabla_h(-\Delta_h)^{-1}u_3$
\rev{gives}
\begin{align*}
I_3={}&-2\sum_{i=1}^2\int_{\R^3}
\bigl(\partial_i\mathbb P_hu_h\cdot\nabla_h\partial_i\theta\bigr)
\partial_i^2\theta\,dx
-2\sum_{i=1}^2\int_{\R^3}
\bigl(\partial_3\partial_i\nabla_h(-\Delta_h)^{-1}u_3
\cdot\nabla_h\partial_i\theta\bigr)\partial_i^2\theta\,dx\\
&-2\sum_{i=1}^2\int_{\R^3}
(\partial_i u_3)(\partial_i\partial_3\theta)(\partial_i^2\theta)\,dx
-2\int_{\R^3}
\bigl(\partial_3u\cdot\nabla\partial_3\theta\bigr)\partial_3^2\theta\,dx\\
\mathrel{\rev{=}}{}&I_{31}+I_{32}+I_{33}+I_{34},
\end{align*}
and
\begin{align*}
I_4={}&-\sum_{i=1}^2\int_{\R^3}
\bigl(\partial_i^2\mathbb P_hu_h\cdot\nabla_h\theta\bigr)
\partial_i^2\theta\,dx
-\sum_{i=1}^2\int_{\R^3}
\bigl(\partial_3\partial_i^2\nabla_h(-\Delta_h)^{-1}u_3
\cdot\nabla_h\theta\bigr)\partial_i^2\theta\,dx\\
&-\sum_{i=1}^2\int_{\R^3}
(\partial_i^2u_3)(\partial_3\theta)(\partial_i^2\theta)\,dx
-\int_{\R^3}(\partial_3^2u_3)(\partial_3\theta)(\partial_3^2\theta)\,dx-\int_{\R^3}
\bigl(\partial_3^2u_h\cdot\nabla_h\theta\bigr)\partial_3^2\theta\,dx\\
\mathrel{\rev{=}}{}&I_{41}+I_{42}+I_{43}+I_{44}+I_{45}.
\end{align*}

\begingroup
For $I_{31}$ and $I_{41}$, \eqref{eq:product-band} gives
\begin{align*}
|I_{31}|
&\mathrel{\rev{=}}\rev{2\left|\sum_{i=1}^2\int_{\R^3}\bigl(\partial_i\mathbb P_hu_h\cdot\nabla_h\partial_i\theta\bigr)\partial_i^2\theta\,dx\right|}\\
&\le C\sum_{i=1}^2\sum_{j\in\mathbb Z}
\|\partial_i\Delta_j^h\mathbb P_hu_h\|_{L^2_{x_3}(\mathbb R)L^\infty_{x_h}(\mathbb R^2)}
\|\nabla_h\partial_i\theta\|_{L^4_{x_3}(\mathbb R)L^2_{x_h}(\mathbb R^2)}
\|\partial_i^2\theta\|_{L^4_{x_3}(\mathbb R)L^2_{x_h}(\mathbb R^2)}\\
&\le C\sum_{i=1}^2\sum_{j\in\mathbb Z}2^j
\|\partial_i\Delta_j^h\mathbb P_hu_h\|_{L^2(\mathbb R^3)}
\|\nabla_h\partial_i\theta\|_{L^2(\mathbb R^3)}^{\frac{3}{4}}
\|\partial_3\nabla_h\partial_i\theta\|_{L^2(\mathbb R^3)}^{\frac{1}{4}}
\|\partial_i^2\theta\|_{L^2(\mathbb R^3)}^{\frac{3}{4}}
\|\partial_3\partial_i^2\theta\|_{L^2(\mathbb R^3)}^{\frac{1}{4}}\\
&\le C\sum_{j\in\mathbb Z}2^{2j}\|\Delta_j^h\mathbb P_hu_h\|_{L^2(\mathbb R^3)}
\|\theta\|_{H^2(\mathbb R^3)}^{\frac{3}{2}}
\|\partial_3\theta\|_{H^2(\mathbb R^3)}^{\frac{1}{2}},
\end{align*}
and
\begin{align*}
|I_{41}|
&\mathrel{\rev{=}}\rev{\left|\sum_{i=1}^2\int_{\R^3}\bigl(\partial_i^2\mathbb P_hu_h\cdot\nabla_h\theta\bigr)\partial_i^2\theta\,dx\right|}\\
&\le C\sum_{i=1}^2\sum_{j\in\mathbb Z}
\|\partial_i^2\Delta_j^h\mathbb P_hu_h\|_{L^2_{x_3}(\mathbb R)L^\infty_{x_h}(\mathbb R^2)}
\|\nabla_h\theta\|_{L^4_{x_3}(\mathbb R)L^2_{x_h}(\mathbb R^2)}
\|\partial_i^2\theta\|_{L^4_{x_3}(\mathbb R)L^2_{x_h}(\mathbb R^2)}\\
&\le C\sum_{i=1}^2\sum_{j\in\mathbb Z}2^j
\|\partial_i^2\Delta_j^h\mathbb P_hu_h\|_{L^2(\mathbb R^3)}
\|\nabla_h\theta\|_{L^2(\mathbb R^3)}^{\frac{3}{4}}
\|\partial_3\nabla_h\theta\|_{L^2(\mathbb R^3)}^{\frac{1}{4}}\|\partial_i^2\theta\|_{L^2(\mathbb R^3)}^{\frac{3}{4}}
\|\partial_3\partial_i^2\theta\|_{L^2(\mathbb R^3)}^{\frac{1}{4}}\\
&\le C\sum_{j\in\mathbb Z}2^{3j}\|\Delta_j^h\mathbb P_hu_h\|_{L^2(\mathbb R^3)}
\|\theta\|_{H^2(\mathbb R^3)}^{\frac{3}{2}}
\|\partial_3\theta\|_{H^2(\mathbb R^3)}^{\frac{1}{2}}.
\end{align*}
Combining the estimates for $I_{31}$ and $I_{41}$, we obtain
\begin{align*}
|I_{31}|+|I_{41}|
&\le C\sum_{j\in\mathbb Z}
\bigl(2^{2j}+2^{3j}\bigr)
\|\Delta_j^h\mathbb P_hu_h\|_{L^2(\mathbb R^3)}
\|\theta\|_{H^2(\mathbb R^3)}^{\frac{3}{2}}
\|\partial_3\theta\|_{H^2(\mathbb R^3)}^{\frac{1}{2}}
\\
&\le C\left(
\sum_{j\le0}2^{2j}
\|\Delta_j^h\mathbb P_hu_h\|_{L^2(\mathbb R^3)}
+\sum_{j>0}2^{3j}
\|\Delta_j^h\mathbb P_hu_h\|_{L^2(\mathbb R^3)}
\right)
\|\theta\|_{H^2(\mathbb R^3)}^{\frac{3}{2}}
\|\partial_3\theta\|_{H^2(\mathbb R^3)}^{\frac{1}{2}},
\end{align*}
where we used $2^{3j}\le 2^{2j}$ for $j\le0$ and
$2^{2j}\le 2^{3j}$ for $j>0$.
\endgroup

For \(I_{32}\) and \(I_{42}\), we first record the Fourier estimates
needed to control the velocity factors. Since \(\nabla\cdot u=0\),
\[
\xi_3\widehat u_3=-\xi_h\cdot\widehat u_h,
\qquad
|\xi|^2|\widehat u_3|^2
=|\xi_h|^2|\widehat u_3|^2
 +|\xi_h\cdot\widehat u_h|^2
\le |\xi_h|^2|\widehat u|^2.
\]
Thus, for \(i=1,2\), Plancherel's identity gives
\begin{align*}
\|\nabla\partial_i\nabla_h(-\Delta_h)^{-1}u_3\|_{L^2(\mathbb R^3)}^2
&\le C\int_{\mathbb R^3}
\frac{|\xi|^2\xi_i^2}{|\xi_h|^2}
|\widehat u_3|^2\,d\xi\\
&\le C\|\partial_i u\|_{L^2(\mathbb R^3)}^2
\le C\|\nabla_hu\|_{L^2(\mathbb R^3)}^2,\\
\|\nabla^2\partial_i\nabla_h(-\Delta_h)^{-1}u_3\|_{L^2(\mathbb R^3)}^2
&\le C\int_{\mathbb R^3}
\frac{|\xi|^4\xi_i^2}{|\xi_h|^2}
|\widehat u_3|^2\,d\xi\\
&\le C\|\nabla\partial_i u\|_{L^2(\mathbb R^3)}^2
\le C\|\nabla\nabla_hu\|_{L^2(\mathbb R^3)}^2.
\end{align*}
Similarly,
\begin{align*}
\|\nabla\partial_i^2\nabla_h(-\Delta_h)^{-1}u_3\|_{L^2(\mathbb R^3)}^2
&\le C\int_{\mathbb R^3}
\frac{|\xi|^2\xi_i^4}{|\xi_h|^2}
|\widehat u_3|^2\,d\xi\\
&\le C\|\partial_i^2u\|_{L^2(\mathbb R^3)}^2
\le C\|\nabla_h^2u\|_{L^2(\mathbb R^3)}^2,\\
\|\nabla^2\partial_i^2\nabla_h(-\Delta_h)^{-1}u_3\|_{L^2(\mathbb R^3)}^2
&\le C\int_{\mathbb R^3}
\frac{|\xi|^4\xi_i^4}{|\xi_h|^2}
|\widehat u_3|^2\,d\xi\\
&\le C\|\nabla\partial_i^2u\|_{L^2(\mathbb R^3)}^2
\le C\|\nabla\nabla_h^2u\|_{L^2(\mathbb R^3)}^2.
\end{align*}
The values of the multipliers on $\xi_h=0$ are immaterial
for $L^2$ functions. Incompressibility removes the apparent
horizontal low-frequency singularity in the differentiated
multipliers used here.
Integrating by parts in \(x_3\), we obtain
\begin{align*}
I_{32}
&=2\sum_{i=1}^{2}\int_{\mathbb R^3}
\partial_i\nabla_h(-\Delta_h)^{-1}u_3
\cdot(\partial_3\nabla_h\partial_i\theta)
\,\partial_i^2\theta\,dx\\
&\quad+2\sum_{i=1}^{2}\int_{\mathbb R^3}
\partial_i\nabla_h(-\Delta_h)^{-1}u_3
\cdot(\nabla_h\partial_i\theta)
\,\partial_3\partial_i^2\theta\,dx.
\end{align*}
H\"older's inequality, Lemma~\ref{directional}(ii), and the preceding Fourier
estimates imply
\begin{align*}
|I_{32}|
&\le C\sum_{i=1}^{2}
\|\partial_i\nabla_h(-\Delta_h)^{-1}u_3\|_{L^\infty(\mathbb R^3)}\\
&\quad\times\Bigl(
\|\partial_3\nabla_h\partial_i\theta\|_{L^2(\mathbb R^3)}
\|\partial_i^2\theta\|_{L^2(\mathbb R^3)}
+\|\nabla_h\partial_i\theta\|_{L^2(\mathbb R^3)}
\|\partial_3\partial_i^2\theta\|_{L^2(\mathbb R^3)}
\Bigr)\\
&\le C\sum_{i=1}^{2}
\|\nabla\partial_i\nabla_h(-\Delta_h)^{-1}u_3\|_{L^2(\mathbb R^3)}^{\frac12}
\|\nabla^2\partial_i\nabla_h(-\Delta_h)^{-1}u_3\|_{L^2(\mathbb R^3)}^{\frac12}\|\theta\|_{H^2(\mathbb R^3)}\|\partial_3\theta\|_{H^2(\mathbb R^3)}\\
&\le C
\|\nabla_hu\|_{L^2(\mathbb R^3)}^{\frac12}
\|\nabla\nabla_hu\|_{L^2(\mathbb R^3)}^{\frac12}
\|\theta\|_{H^2(\mathbb R^3)}\|\partial_3\theta\|_{H^2(\mathbb R^3)}\\
&\le C\|\nabla_hu\|_{H^2(\mathbb R^3)}
\|\theta\|_{H^2(\mathbb R^3)}\|\partial_3\theta\|_{H^2(\mathbb R^3)}.
\end{align*}
For \(I_{42}\), integration by parts in \(x_3\) gives
\begin{align*}
I_{42}
&=\sum_{i=1}^{2}\int_{\mathbb R^3}
\partial_i^2\nabla_h(-\Delta_h)^{-1}u_3
\cdot(\partial_3\nabla_h\theta)
\,\partial_i^2\theta\,dx\\
&\quad+\sum_{i=1}^{2}\int_{\mathbb R^3}
\partial_i^2\nabla_h(-\Delta_h)^{-1}u_3
\cdot(\nabla_h\theta)
\,\partial_3\partial_i^2\theta\,dx.
\end{align*}
Applying H\"older's inequality and Lemma~\ref{directional}(ii) once more, we find
\begin{align*}
|I_{42}|
&\le C\sum_{i=1}^{2}
\|\partial_i^2\nabla_h(-\Delta_h)^{-1}u_3\|_{L^\infty(\mathbb R^3)}\\
&\quad\times\Bigl(
\|\partial_3\nabla_h\theta\|_{L^2(\mathbb R^3)}
\|\partial_i^2\theta\|_{L^2(\mathbb R^3)}
+\|\nabla_h\theta\|_{L^2(\mathbb R^3)}
\|\partial_3\partial_i^2\theta\|_{L^2(\mathbb R^3)}
\Bigr)\\
&\le C\sum_{i=1}^{2}
\|\nabla\partial_i^2\nabla_h(-\Delta_h)^{-1}u_3\|_{L^2(\mathbb R^3)}^{\frac12}
\|\nabla^2\partial_i^2\nabla_h(-\Delta_h)^{-1}u_3\|_{L^2(\mathbb R^3)}^{\frac12}\|\theta\|_{H^2(\mathbb R^3)}\|\partial_3\theta\|_{H^2(\mathbb R^3)}\\
&\le C
\|\nabla_h^2u\|_{L^2(\mathbb R^3)}^{\frac12}
\|\nabla\nabla_h^2u\|_{L^2(\mathbb R^3)}^{\frac12}
\|\theta\|_{H^2(\mathbb R^3)}\|\partial_3\theta\|_{H^2(\mathbb R^3)}\\
&\le C\|\nabla_hu\|_{H^2(\mathbb R^3)}
\|\theta\|_{H^2(\mathbb R^3)}\|\partial_3\theta\|_{H^2(\mathbb R^3)}.
\end{align*}

For $I_{33}$ and $I_{43}$, H\"older's inequality and
Lemma~\ref{directional}(ii) give
\begin{align*}
|I_{33}|
&\mathrel{\rev{=}}\rev{2\left|\sum_{i=1}^2\int_{\R^3}(\partial_i u_3)(\partial_i\partial_3\theta)(\partial_i^2\theta)\,dx\right|}\\
&\le C\sum_{i=1}^2\|\partial_i u_3\|_{L^\infty(\mathbb R^3)}
\|\partial_i\partial_3\theta\|_{L^2(\mathbb R^3)}\|\partial_i^2\theta\|_{L^2(\mathbb R^3)}\\
&\le C\sum_{i=1}^2\|\partial_i u_3\|_{H^2(\mathbb R^3)}
\|\partial_i\partial_3\theta\|_{L^2(\mathbb R^3)}\|\partial_i^2\theta\|_{L^2(\mathbb R^3)}\\
&\le C\|\nabla_hu\|_{H^2(\mathbb R^3)}\|\partial_3\theta\|_{H^2(\mathbb R^3)}\|\theta\|_{H^2(\mathbb R^3)},
\end{align*}
and
\begin{align*}
|I_{43}|
&\mathrel{\rev{=}}\rev{\left|\sum_{i=1}^2\int_{\R^3}(\partial_i^2u_3)(\partial_3\theta)(\partial_i^2\theta)\,dx\right|}\\
&\le C\sum_{i=1}^2\|\partial_i^2u_3\|_{L^2(\mathbb R^3)}
\|\partial_3\theta\|_{L^\infty(\mathbb R^3)}\|\partial_i^2\theta\|_{L^2(\mathbb R^3)}\\
&\le C\sum_{i=1}^2\|\partial_i^2u_3\|_{L^2(\mathbb R^3)}
\|\partial_3\theta\|_{H^2(\mathbb R^3)}\|\partial_i^2\theta\|_{L^2(\mathbb R^3)}\\
&\le C\|\nabla_hu\|_{H^2(\mathbb R^3)}\|\partial_3\theta\|_{H^2(\mathbb R^3)}\|\theta\|_{H^2(\mathbb R^3)}.
\end{align*}
\rev{For $I_{34}$}, \eqref{eq:product-632} yields
\begin{align*}
|I_{34}|
&\mathrel{\rev{=}}\rev{2\left|\int_{\R^3}\bigl(\partial_3u\cdot\nabla\partial_3\theta\bigr)\partial_3^2\theta\,dx\right|}\\
&\le C\|\partial_3u\|_{L^6(\mathbb R^3)}
\|\nabla\partial_3\theta\|_{L^3(\mathbb R^3)}\|\partial_3^2\theta\|_{L^2(\mathbb R^3)}\\
&\le C\|\partial_3u\|_{L^6(\mathbb R^3)}
\|\nabla\partial_3\theta\|_{L^2(\mathbb R^3)}^{\frac{1}{2}}
\|\nabla\partial_3\theta\|_{L^6(\mathbb R^3)}^{\frac{1}{2}}
\|\partial_3^2\theta\|_{L^2(\mathbb R^3)}\\
&\le C\|\nabla\partial_3u\|_{L^2(\mathbb R^3)}
\|\nabla\partial_3\theta\|_{L^2(\mathbb R^3)}^{\frac{1}{2}}
\|\nabla^2\partial_3\theta\|_{L^2(\mathbb R^3)}^{\frac{1}{2}}
\|\partial_3^2\theta\|_{L^2(\mathbb R^3)}\\
&\le C\|u\|_{H^2(\mathbb R^3)}\|\partial_3\theta\|_{H^2(\mathbb R^3)}^2.
\end{align*}
Using H\"older's inequality, $\partial_3u_3=-\nabla_h\cdot u_h$,
Lemma~\ref{directional}(ii), and Young's inequality, we have
\begin{align*}
|I_{44}|
&\mathrel{\rev{=}}\rev{\left|\int_{\R^3}(\partial_3^2u_3)(\partial_3\theta)(\partial_3^2\theta)\,dx\right|}\\
&\le C\|\partial_3^2u_3\|_{L^2(\mathbb R^3)}
\|\partial_3\theta\|_{L^\infty(\mathbb R^3)}\|\partial_3^2\theta\|_{L^2(\mathbb R^3)}\\
&\le C\|\nabla_h\partial_3u_h\|_{L^2(\mathbb R^3)}
\|\partial_3\theta\|_{H^2(\mathbb R^3)}\|\partial_3^2\theta\|_{L^2(\mathbb R^3)}\\
&\le C\|\nabla_hu\|_{H^2(\mathbb R^3)}\|\partial_3\theta\|_{H^2(\mathbb R^3)}\|\theta\|_{H^2(\mathbb R^3)}\\
&\le C\|\theta\|_{H^2(\mathbb R^3)}
\left(\|\nabla_hu\|_{H^2(\mathbb R^3)}^2+\|\partial_3\theta\|_{H^2(\mathbb R^3)}^2\right).
\end{align*}
For $I_{45}$, Lemma~\ref{second-order-products}(i) and Young's inequality give
\begin{align*}
|I_{45}|
&\mathrel{\rev{=}}\rev{\left|\int_{\R^3}\bigl(\partial_3^2u_h\cdot\nabla_h\theta\bigr)\partial_3^2\theta\,dx\right|}\\
&\le C\|\partial_3^2u_h\|_{L^2_{x_3}(\mathbb R)L^2_{x_2}(\mathbb R)L^\infty_{x_1}(\mathbb R)}
\|\nabla_h\theta\|_{L^\infty_{x_3}(\mathbb R)L^2_{x_h}(\mathbb R^2)}
\|\partial_3^2\theta\|_{L^2_{x_3}(\mathbb R)L^\infty_{x_2}(\mathbb R)L^2_{x_1}(\mathbb R)}\\
&\le C\|\partial_3^2u_h\|_{L^2(\mathbb R^3)}^{\frac{1}{2}}
\|\partial_1\partial_3^2u_h\|_{L^2(\mathbb R^3)}^{\frac{1}{2}}
\|\nabla_h\theta\|_{L^2(\mathbb R^3)}^{\frac{1}{2}}
\|\partial_3\nabla_h\theta\|_{L^2(\mathbb R^3)}^{\frac{1}{2}}\|\partial_3^2\theta\|_{L^2(\mathbb R^3)}^{\frac{1}{2}}
\|\partial_2\partial_3^2\theta\|_{L^2(\mathbb R^3)}^{\frac{1}{2}}\\
&\le C\|u\|_{H^2(\mathbb R^3)}^{\frac{1}{2}}
\|\nabla_hu\|_{H^2(\mathbb R^3)}^{\frac{1}{2}}
\|\theta\|_{H^2(\mathbb R^3)}^{\frac{1}{2}}
\|\partial_3\theta\|_{H^2(\mathbb R^3)}^{\frac{3}{2}}\\
&\le C(\|u\|_{H^2(\mathbb R^3)}+\|\theta\|_{H^2(\mathbb R^3)})
\left(\|\nabla_hu\|_{H^2(\mathbb R^3)}^2+\|\partial_3\theta\|_{H^2(\mathbb R^3)}^2\right).
\end{align*}
\rev{We therefore obtain}
\begin{align}
|I_3|+|I_4|
\le{}&C(\|u\|_{H^2(\mathbb R^3)}+\|\theta\|_{H^2(\mathbb R^3)})
\left(\|\nabla_hu\|_{H^2(\mathbb R^3)}^2+\|\partial_3\theta\|_{H^2(\mathbb R^3)}^2\right)\notag\\
&+C\left(\sum_{j\le0}2^{2j}\|\Delta_j^h\mathbb P_hu_h\|_{L^2(\mathbb R^3)}
+\sum_{j>0}2^{3j}\|\Delta_j^h\mathbb P_hu_h\|_{L^2(\mathbb R^3)}\right)
\|\theta\|_{H^2(\mathbb R^3)}^{\frac{3}{2}}
\|\partial_3\theta\|_{H^2(\mathbb R^3)}^{\frac{1}{2}}.
\label{theta-bound}
\end{align}
Substituting \eqref{u-bound} and \eqref{theta-bound} into
\eqref{energy-identity}, adding the differential form of the
preceding $L^2$ energy identity, and using the norm equivalences
for the dissipation terms, we obtain
\begin{align}
&\frac{d}{dt}\left[\|u\|_{L^2(\mathbb R^3)}^2+\|\theta\|_{L^2(\mathbb R^3)}^2
+\sum_{i=1}^3\bigl(\|\partial_i^2u\|_{L^2(\mathbb R^3)}^2
+\|\partial_i^2\theta\|_{L^2(\mathbb R^3)}^2\bigr)\right]\notag\\
&\quad+c_{\nu,\kappa}\left(
\|\nabla_hu\|_{H^2(\mathbb R^3)}^2+\|\partial_3\theta\|_{H^2(\mathbb R^3)}^2\right)\notag\\
\le{}& C(\|u\|_{H^2(\mathbb R^3)}+\|\theta\|_{H^2(\mathbb R^3)})
\left(\|\nabla_hu\|_{H^2(\mathbb R^3)}^2+\|\partial_3\theta\|_{H^2(\mathbb R^3)}^2\right)\notag\\
&+C\left(\sum_{j\le0}2^{2j}\|\Delta_j^h\Ph u_h\|_{L^2(\mathbb R^3)}
+\sum_{j>0}2^{3j}\|\Delta_j^h\Ph u_h\|_{L^2(\mathbb R^3)}\right)\|\theta\|_{H^2(\mathbb R^3)}^{\frac{3}{2}}
\|\partial_3\theta\|_{H^2(\mathbb R^3)}^{\frac{1}{2}}.
\label{energy-differential}
\end{align}
Integrating \eqref{energy-differential} over $[0,t]$, taking the
supremum in time, and using the norm equivalence and the definition
of $E(t)$, we obtain
\begin{align}
E(t)\le{}&CE(0)+CE(t)^{\frac{3}{2}}+C\int_0^t\left(
\sum_{j\le0}2^{2j}\|\Delta_j^h\Ph u_h(\tau)\|_{L^2(\mathbb R^3)}
+\sum_{j>0}2^{3j}\|\Delta_j^h\Ph u_h(\tau)\|_{L^2(\mathbb R^3)}
\right)\notag\\
&\times\|\theta(\tau)\|_{H^2(\mathbb R^3)}^{\frac{3}{2}}
\|\partial_3\theta(\tau)\|_{H^2(\mathbb R^3)}^{\frac{1}{2}}\,d\tau.
\label{eq:energy-integrated}
\end{align}
Here we have used
\begin{align*}
&\int_0^t\bigl(\|u(\tau)\|_{H^2(\mathbb R^3)}+\|\theta(\tau)\|_{H^2(\mathbb R^3)}\bigr)
\left(\|\nabla_hu(\tau)\|_{H^2(\mathbb R^3)}^2
+\|\partial_3\theta(\tau)\|_{H^2(\mathbb R^3)}^2\right)\,d\tau\\
\le{}&CE(t)^{\frac{1}{2}}\int_0^t
\left(\nu\|\nabla_hu(\tau)\|_{H^2(\mathbb R^3)}^2
+\kappa\|\partial_3\theta(\tau)\|_{H^2(\mathbb R^3)}^2\right)\,d\tau
\le CE(t)^{\frac{3}{2}}.
\end{align*}
For the last integral in \eqref{eq:energy-integrated},
H\"older's inequality in time, with exponents $\frac{4}{3}$ and $4$,
gives
\begin{align*}
&\int_0^t\left(
\sum_{j\le0}2^{2j}\|\Delta_j^h\Ph u_h(\tau)\|_{L^2(\mathbb R^3)}
+\sum_{j>0}2^{3j}\|\Delta_j^h\Ph u_h(\tau)\|_{L^2(\mathbb R^3)}
\right)\\
&\qquad\times\|\theta(\tau)\|_{H^2(\mathbb R^3)}^{\frac{3}{2}}
\|\partial_3\theta(\tau)\|_{H^2(\mathbb R^3)}^{\frac{1}{2}}\,d\tau\\
\le{}&\left\|
\sum_{j\le0}2^{2j}\|\Delta_j^h\Ph u_h\|_{L^2(\mathbb R^3)}
+\sum_{j>0}2^{3j}\|\Delta_j^h\Ph u_h\|_{L^2(\mathbb R^3)}
\right\|_{L^{\frac{4}{3}}(0,t)}\\
&\times\left(\int_0^t\|\theta(\tau)\|_{H^2(\mathbb R^3)}^6
\|\partial_3\theta(\tau)\|_{H^2(\mathbb R^3)}^2\,d\tau\right)^{\frac{1}{4}}\\
\le{}&\left\|
\sum_{j\le0}2^{2j}\|\Delta_j^h\Ph u_h\|_{L^2(\mathbb R^3)}
+\sum_{j>0}2^{3j}\|\Delta_j^h\Ph u_h\|_{L^2(\mathbb R^3)}
\right\|_{L^{\frac{4}{3}}(0,t)}\\
&\times\sup_{0\le\tau\le t}\|\theta(\tau)\|_{H^2(\mathbb R^3)}^{\frac{3}{2}}
\left(\int_0^t\|\partial_3\theta(\tau)\|_{H^2(\mathbb R^3)}^2\,d\tau\right)^{\frac{1}{4}}\\
\le{}&CE(t)\left\|
\sum_{j\le0}2^{2j}\|\Delta_j^h\Ph u_h\|_{L^2(\mathbb R^3)}
+\sum_{j>0}2^{3j}\|\Delta_j^h\Ph u_h\|_{L^2(\mathbb R^3)}
\right\|_{L^{\frac{4}{3}}(0,t)}.
\end{align*}
In the last inequality, we have used
\[
\sup_{0\le\tau\le t}\|\theta(\tau)\|_{H^2(\mathbb R^3)}^{\frac{3}{2}}
\left(\int_0^t\|\partial_3\theta(\tau)\|_{H^2(\mathbb R^3)}^2\,d\tau\right)^{\frac{1}{4}}
\le CE(t)^{\frac{3}{4}}E(t)^{\frac{1}{4}}=CE(t).
\]
Consequently,
\begin{align}
E(t)\le{}&CE(0)+CE(t)^{\frac{3}{2}}\notag\\
&+CE(t)\left\|
\sum_{j\le0}2^{2j}\|\Delta_j^h\Ph u_h\|_{L^2(\mathbb R^3)}
+\sum_{j>0}2^{3j}\|\Delta_j^h\Ph u_h\|_{L^2(\mathbb R^3)}
\right\|_{L^{\frac{4}{3}}(0,t)}.
\label{eq:energy-time-reduction}
\end{align}

To close \eqref{eq:energy-time-reduction}, we need to control
the space--time norm of $\mathbb P_hu_h$ on the right-hand side.
The following proposition provides the required bound.
\begin{proposition}\label{heat}
A smooth solution on $[0,T]$ satisfies
\begin{align}
&\left\|
\sum_{j\le0}2^{2j}\|\Delta_j^h\Ph u_h\|_{L^2(\mathbb R^3)}
+\sum_{j>0}2^{3j}\|\Delta_j^h\Ph u_h\|_{L^2(\mathbb R^3)}
\right\|_{L^{\frac{4}{3}}(0,T)}\notag\\
\le{}& C\|u_0\|_{H^2(\mathbb R^3)}+C
\left(\sup_{0\le t\le T}\|u(t)\|_{H^2(\mathbb R^3)}^2\right)^{\frac{1}{4}}
\left(\int_0^T\|\nabla_hu(t)\|_{H^2(\mathbb R^3)}^2\,dt\right)^{\frac{3}{4}}.
\label{heat-bound}
\end{align}
The constant depends only on $\nu$ and the dyadic partition
and is independent of $T$.
\end{proposition}

The proof uses the horizontal Bernstein's inequalities in~\cite[Lemma~2.1]{BCD2011} and a dyadic time-convolution argument
adapted from~\cite[Proposition~3.1]{ArsenioGallagher2020}.
The nonlinear term is controlled by the $H^2$ norm of the
velocity and its horizontal dissipation.
\begin{proof}
\rev{Applying the horizontal projection to the velocity equation} gives
\begin{align*}
\partial_t\Ph u_h-\nu\Delta_h\Ph u_h
=-\Ph(u\cdot\nabla u_h).
\end{align*}
\begingroup
Duhamel's formula gives
\[
\Ph u_h(t)
=
\underbrace{e^{\nu t\Delta_h}\Ph u_{0,h}}
_{\text{Step 1: initial-data term}}
-\underbrace{\int_0^t e^{\nu(t-\tau)\Delta_h}
\Ph(u\cdot\nabla u_h)(\tau)\,d\tau}
_{\substack{\text{Step 2: time-convolution estimate}\\
\text{Step 3: estimate of }u\cdot\nabla u_h}}.
\]
\endgroup
\rev{Applying $\Delta_j^h$ and using the horizontal heat semigroup estimate,
we obtain}
\begin{align*}
&\|\Delta_j^h\Ph u_h(t)\|_{L^2(\mathbb R^3)}\le{} e^{-c\nu2^{2j}t}\|\Delta_j^h\Ph u_{0,h}\|_{L^2(\mathbb R^3)}+\int_0^t e^{-c\nu2^{2j}(t-\tau)}
\|\Delta_j^h(u\cdot\nabla u_h)(\tau)\|_{L^2(\mathbb R^3)}\,d\tau.
\end{align*}
\rev{Here we have used the $L^2$ boundedness of the projection and its
commutation with the dyadic} blocks.

\textit{\rev{Step 1. Estimate of the initial-data term.}}
Since
\begin{align*}
\|e^{-c\nu2^{2j}t}\|_{L^{\frac{4}{3}}(0,\infty)}
=C2^{-\frac{3j}{2}},
\end{align*}
the \rev{initial-data term} contributes at most
\begin{align*}
&C\left(
\sum_{j\le0}2^{\frac{j}{2}}\|\Delta_j^hu_0\|_{L^2(\mathbb R^3)}
+\sum_{j>0}2^{-\frac{j}{2}}2^{2j}\|\Delta_j^hu_0\|_{L^2(\mathbb R^3)}\right)\\
\le{}& C
\left(\sum_{j\le0}2^j\right)^{\frac{1}{2}}
\left(\sum_{j\le0}\|\Delta_j^hu_0\|_{L^2(\mathbb R^3)}^2\right)^{\frac{1}{2}}+C
\left(\sum_{j>0}2^{-j}\right)^{\frac{1}{2}}
\left(\sum_{j>0}2^{4j}\|\Delta_j^hu_0\|_{L^2(\mathbb R^3)}^2\right)^{\frac{1}{2}}\\
\le{}& C\|u_0\|_{H^2(\mathbb R^3)}.
\end{align*}

\textit{Step 2. The time-convolution estimate.}
For a nonnegative $g\in L^4(\R)$, the one-sided Hardy--Littlewood
maximal inequality gives
\begin{align*}
\left\|\sup_{\rho>0}\frac{1}{\rho}
\int_\tau^{\tau+\rho}g(t)\,dt\right\|_{L^4_\tau(\R)}
\le C\|g\|_{L^4(\R)}.
\end{align*}
Here $\rho>0$ denotes the length of the interval
$[\tau,\tau+\rho]$.
Indeed, the one-sided maximal function is bounded by twice
the centered Hardy--Littlewood maximal function, and the
corresponding centered maximal operator is bounded on
$L^4(\mathbb R)$.
To bound the exponential convolution by the one-sided
maximal function above,
divide the positive half-line into
$[0,(c\nu2^{2j})^{-1}]$ and
$[2^{n-1}(c\nu2^{2j})^{-1},2^n(c\nu2^{2j})^{-1}]$, $n\ge1$.
On these intervals the exponential is at most $1$ and
$e^{-2^{n-1}}$, respectively. Hence
\begin{align*}
&\int_0^\infty c\nu2^{2j}e^{-c\nu2^{2j}r}
g(\tau+r)\,dr\\
\le{}&
c\nu2^{2j}\int_0^{(c\nu2^{2j})^{-1}}
g(\tau+r)\,dr+\sum_{n\ge1}c\nu2^{2j}e^{-2^{n-1}}
\int_0^{2^n(c\nu2^{2j})^{-1}}
g(\tau+r)\,dr\\
\le{}&
\left(1+\sum_{n\ge1}2^ne^{-2^{n-1}}\right)
\sup_{\rho>0}\frac{1}{\rho}
\int_\tau^{\tau+\rho}g(t)\,dt\\
\le{}&
C\sup_{\rho>0}\frac{1}{\rho}
\int_\tau^{\tau+\rho}g(t)\,dt,
\end{align*}
uniformly in $j$.

Since all summands are nonnegative, Tonelli's theorem
and the preceding kernel estimate give
\begin{align*}
&\int_0^Tg(t)\sum_{j\le0}2^{2j}
\int_0^t e^{-c\nu2^{2j}(t-\tau)}
\|\Delta_j^h(u\cdot\nabla u_h)(\tau)\|_{L^2(\mathbb R^3)}\,d\tau\,dt\\
&+\int_0^Tg(t)\sum_{j>0}2^{3j}
\int_0^t e^{-c\nu2^{2j}(t-\tau)}
\|\Delta_j^h(u\cdot\nabla u_h)(\tau)\|_{L^2(\mathbb R^3)}\,d\tau\,dt\\
={}&\int_0^T\sum_{j\le0}2^{2j}
\|\Delta_j^h(u\cdot\nabla u_h)(\tau)\|_{L^2(\mathbb R^3)}
\int_\tau^T e^{-c\nu2^{2j}(t-\tau)}g(t)\,dt\,d\tau\\
&+\int_0^T\sum_{j>0}2^{3j}
\|\Delta_j^h(u\cdot\nabla u_h)(\tau)\|_{L^2(\mathbb R^3)}
\int_\tau^T e^{-c\nu2^{2j}(t-\tau)}g(t)\,dt\,d\tau\\
\le{}& C\int_0^T
\left(\sum_{j\le0}\|\Delta_j^h(u\cdot\nabla u_h)(\tau)\|_{L^2(\mathbb R^3)}
+\sum_{j>0}2^j\|\Delta_j^h(u\cdot\nabla u_h)(\tau)\|_{L^2(\mathbb R^3)}\right)\\
&\times\sup_{\rho>0}\frac{1}{\rho}
\int_\tau^{\tau+\rho}g(t)\,dt\,d\tau\\
\le{}& C
\left\|\sum_{j\le0}\|\Delta_j^h(u\cdot\nabla u_h)\|_{L^2(\mathbb R^3)}
+\sum_{j>0}2^j\|\Delta_j^h(u\cdot\nabla u_h)\|_{L^2(\mathbb R^3)}
\right\|_{L^{\frac{4}{3}}(0,T)}\|g\|_{L^4(\R)}.
\end{align*}
Applying the preceding argument separately to the low-
and high-frequency sums and taking the supremum over
nonnegative $g\in L^4(\mathbb R)$ with
$\|g\|_{L^4(\mathbb R)}\le1$, we obtain by duality
\begin{align*}
&\left\|
\sum_{j\le0}2^{2j}\int_0^t
e^{-c\nu2^{2j}(t-\tau)}
\|\Delta_j^h(u\cdot\nabla u_h)(\tau)\|_{L^2(\mathbb R^3)}\,d\tau
\right\|_{L^{\frac{4}{3}}(0,T)}\\
\le{}& C\left\|
\sum_{j\le0}
\|\Delta_j^h(u\cdot\nabla u_h)\|_{L^2(\mathbb R^3)}
\right\|_{L^{\frac{4}{3}}(0,T)}
\end{align*}
and
\begin{align*}
&\left\|
\sum_{j>0}2^{3j}\int_0^t
e^{-c\nu2^{2j}(t-\tau)}
\|\Delta_j^h(u\cdot\nabla u_h)(\tau)\|_{L^2(\mathbb R^3)}\,d\tau
\right\|_{L^{\frac{4}{3}}(0,T)}\\
\le{}& C\left\|
\sum_{j>0}2^j
\|\Delta_j^h(u\cdot\nabla u_h)\|_{L^2(\mathbb R^3)}
\right\|_{L^{\frac{4}{3}}(0,T)}.
\end{align*}
The constants are independent of $T$.

\textit{Step 3. \rev{Estimate of the nonlinear term}.}
For $r=0,1$, Lemmas~\ref{directional}(i)
and~\ref{lem:sobolev-interpolation}, together with the
Cauchy--Schwarz inequality in the dyadic index and Plancherel's
identity, give
\begin{align*}
&\sum_j2^{(2r+1)j}
\|\Delta_j^hu_h\|_{L^\infty_{x_3}(\mathbb R)L^2_{x_h}(\mathbb R^2)}^2\\
\le{}& C\sum_j2^{(2r+1)j}
\|\Delta_j^hu_h\|_{L^2(\mathbb R^3)}\|\Delta_j^h\partial_3u_h\|_{L^2(\mathbb R^3)}\\
\le{}& C\left(\sum_j2^{(2r+1)j}\|\Delta_j^hu_h\|_{L^2(\mathbb R^3)}^2\right)^{\frac{1}{2}}
\left(\sum_j2^{(2r+1)j}\|\Delta_j^h\partial_3u_h\|_{L^2(\mathbb R^3)}^2\right)^{\frac{1}{2}}\\
\le{}& C\|\Lambda_h^{r+\frac{1}{2}}u_h\|_{L^2(\mathbb R^3)}
\|\Lambda_h^{r+\frac{1}{2}}\partial_3u_h\|_{L^2(\mathbb R^3)}\\
\le{}& C\|\Lambda_h^ru_h\|_{L^2(\mathbb R^3)}^{\frac{1}{2}}
\|\Lambda_h^{r+1}u_h\|_{L^2(\mathbb R^3)}^{\frac{1}{2}}
\|\Lambda_h^r\partial_3u_h\|_{L^2(\mathbb R^3)}^{\frac{1}{2}}
\|\Lambda_h^{r+1}\partial_3u_h\|_{L^2(\mathbb R^3)}^{\frac{1}{2}}\\
\le{}& C\|u\|_{H^2(\mathbb R^3)}\|\nabla_hu\|_{H^2(\mathbb R^3)}.
\end{align*}
\rev{For the vertical velocity component $u_3$, Lemma~\ref{directional}(i) and the identity
$\partial_3u_3=-\nabla_h\cdot u_h$ give}
\begin{align*}
&\sum_j2^{(2r+1)j}
\|\Delta_j^hu_3\|_{L^\infty_{x_3}(\mathbb R)L^2_{x_h}(\mathbb R^2)}^2\\
\le& C\sum_j2^{(2r+1)j}
\|\Delta_j^hu_3\|_{L^2(\mathbb R^3)}\|\Delta_j^h\partial_3u_3\|_{L^2(\mathbb R^3)}\\
\le& C\sum_j2^{(2r+2)j}
\|\Delta_j^hu_3\|_{L^2(\mathbb R^3)}\|\Delta_j^hu_h\|_{L^2(\mathbb R^3)}\\
\le& C\left(\sum_j2^{(2r+2)j}\|\Delta_j^hu_3\|_{L^2(\mathbb R^3)}^2\right)^{\frac{1}{2}}
\left(\sum_j2^{(2r+2)j}\|\Delta_j^hu_h\|_{L^2(\mathbb R^3)}^2\right)^{\frac{1}{2}}\\
\le& C\|\Lambda_h^{r+1}u_3\|_{L^2(\mathbb R^3)}\|\Lambda_h^{r+1}u_h\|_{L^2(\mathbb R^3)}
\le& C\|\nabla_hu\|_{H^2(\mathbb R^3)}^2.
\end{align*}
Using Lemma~\ref{lem:sobolev-interpolation}
for the second estimate, we also have
\begin{align*}
\|\Lambda_h^{r+\frac{1}{2}}\nabla_hu_h\|_{L^2(\mathbb R^3)}
&\le C\|\nabla_hu\|_{H^2(\mathbb R^3)},\\
\|\Lambda_h^{r+\frac{1}{2}}\partial_3u_h\|_{L^2(\mathbb R^3)}
&\le C\|u\|_{H^2(\mathbb R^3)}^{\frac{1}{2}}
\|\nabla_hu\|_{H^2(\mathbb R^3)}^{\frac{1}{2}}.
\end{align*}
By \eqref{eq:weighted-product}, for $r=0,1$,
\begin{align*}
\sum_j2^{rj}\|\Delta_j^h(u_h\cdot\nabla_hu_h)\|_{L^2(\mathbb R^3)}
\le{}& C\left(\sum_j2^j\|\Delta_j^hu_h\|_{L^\infty_{x_3}(\mathbb R)L^2_{x_h}(\mathbb R^2)}^2\right)^{\frac{1}{2}}
\|\Lambda_h^{r+\frac{1}{2}}\nabla_hu_h\|_{L^2(\mathbb R^3)}\\
&+C\left(\sum_j2^{(2r+1)j}\|\Delta_j^hu_h\|_{L^\infty_{x_3}(\mathbb R)L^2_{x_h}(\mathbb R^2)}^2\right)^{\frac{1}{2}}
\|\Lambda_h^{\frac{1}{2}}\nabla_hu_h\|_{L^2(\mathbb R^3)}\\
\le{}& C\|u\|_{H^2(\mathbb R^3)}^{\frac{1}{2}}\|\nabla_hu\|_{H^2(\mathbb R^3)}^{\frac{3}{2}},\\[4pt]
\sum_j2^{rj}\|\Delta_j^h(u_3\partial_3u_h)\|_{L^2(\mathbb R^3)}
\le{}& C\left(\sum_j2^j\|\Delta_j^hu_3\|_{L^\infty_{x_3}(\mathbb R)L^2_{x_h}(\mathbb R^2)}^2\right)^{\frac{1}{2}}
\|\Lambda_h^{r+\frac{1}{2}}\partial_3u_h\|_{L^2(\mathbb R^3)}\\
&+C\left(\sum_j2^{(2r+1)j}\|\Delta_j^hu_3\|_{L^\infty_{x_3}(\mathbb R)L^2_{x_h}(\mathbb R^2)}^2\right)^{\frac{1}{2}}
\|\Lambda_h^{\frac{1}{2}}\partial_3u_h\|_{L^2(\mathbb R^3)}\\
\le{}& C\|\nabla_hu\|_{H^2(\mathbb R^3)}
\|u\|_{H^2(\mathbb R^3)}^{\frac{1}{2}}\|\nabla_hu\|_{H^2(\mathbb R^3)}^{\frac{1}{2}}\\
\le{}&C\|u\|_{H^2(\mathbb R^3)}^{\frac{1}{2}}\|\nabla_hu\|_{H^2(\mathbb R^3)}^{\frac{3}{2}}.
\end{align*}
Adding the two estimates gives
\begin{align*}
\sum_j2^{rj}\|\Delta_j^h(u\cdot\nabla u_h)\|_{L^2(\mathbb R^3)}
\le C\|u\|_{H^2(\mathbb R^3)}^{\frac{1}{2}}\|\nabla_hu\|_{H^2(\mathbb R^3)}^{\frac{3}{2}},
\qquad r=0,1.
\end{align*}
\rev{Taking the unweighted estimate at low frequencies and the weighted
estimate at high frequencies, we obtain}
\begin{equation}\label{eq:nonlinear-mixed-frequency}
\begin{aligned}
&\sum_{j\le0}
\|\Delta_j^h(u\cdot\nabla u_h)\|_{L^2(\mathbb R^3)}
+\sum_{j>0}2^j
\|\Delta_j^h(u\cdot\nabla u_h)\|_{L^2(\mathbb R^3)}\le
C\|u\|_{H^2(\mathbb R^3)}^{\frac{1}{2}}
\|\nabla_hu\|_{H^2(\mathbb R^3)}^{\frac{3}{2}}.
\end{aligned}
\end{equation}
Finally,
\begin{align*}
\left\|\|u\|_{H^2(\mathbb R^3)}^{\frac{1}{2}}
\|\nabla_hu\|_{H^2(\mathbb R^3)}^{\frac{3}{2}}\right\|_{L^{\frac{4}{3}}(0,T)}
={}& \left(\int_0^T\|u(t)\|_{H^2(\mathbb R^3)}^{\frac{2}{3}}
\|\nabla_hu(t)\|_{H^2(\mathbb R^3)}^2\,dt\right)^{\frac{3}{4}}\\
\le{}& \left(\sup_{0\le t\le T}\|u(t)\|_{H^2(\mathbb R^3)}^2\right)^{\frac{1}{4}}
\left(\int_0^T\|\nabla_hu(t)\|_{H^2(\mathbb R^3)}^2\,dt\right)^{\frac{3}{4}}.
\end{align*}
Combining \eqref{eq:nonlinear-mixed-frequency}
and the preceding time estimate with Steps~1--2
proves \eqref{heat-bound}.
\end{proof}

By Proposition~\ref{heat} and the definition of $E(t)$,
\begin{align}
&\left\|\sum_{j\le0}2^{2j}\|\Delta_j^h\Ph u_h\|_{L^2(\mathbb R^3)}
+\sum_{j>0}2^{3j}\|\Delta_j^h\Ph u_h\|_{L^2(\mathbb R^3)}
\right\|_{L^{\frac{4}{3}}(0,t)}\notag\\
\le{}& C\|u_0\|_{H^2(\mathbb R^3)}
+C\left(\sup_{0\le\tau\le t}\|u(\tau)\|_{H^2(\mathbb R^3)}^2\right)^{\frac{1}{4}}
\left(\int_0^t\|\nabla_hu(\tau)\|_{H^2(\mathbb R^3)}^2\,d\tau\right)^{\frac{3}{4}}\notag\\
\le{}& C E(0)^{\frac{1}{2}}+C E(t).
\label{eq:heat-energy-bound}
\end{align}
Substituting \eqref{eq:heat-energy-bound} into
\eqref{eq:energy-time-reduction} and using
$E(0)^{\frac{1}{2}}E(t)\le E(t)^{\frac{3}{2}}$, we obtain
\begin{align}
E(t)\le C_0E(0)+C_1\left(E(t)^{\frac{3}{2}}+E(t)^2\right).
\label{bootstrap}
\end{align}
The constants $C_0,C_1\ge1$ depend only on $\nu$, $\kappa$
and the fixed frequency partition.

To close \eqref{bootstrap}, choose $\varepsilon>0$ such that
\[
4C_0\varepsilon^2\le1,
\qquad
4C_1\sqrt{C_0}\,\varepsilon\le\frac{1}{2}.
\]
Assume $E(0)^{\frac{1}{2}}\le\varepsilon$. If $E(0)>0$, then
$E(0)<4C_0E(0)$, and continuity gives
\[
E(t)\le4C_0E(0)
\]
on a short time interval. \rev{As long as} this bound holds,
$E(t)\le1$ and $E(t)^2\le E(t)^{\frac{3}{2}}$. \rev{Thus}
\eqref{bootstrap} implies
\begin{align*}
E(t)
\le{}&C_0E(0)+2C_1E(t)^{\frac{3}{2}}\\
\le{}&C_0E(0)+4C_1\sqrt{C_0}\,E(0)^{\frac{1}{2}}E(t)\\
\le{}&C_0E(0)+\frac{1}{2}E(t).
\end{align*}
Thus,
\begin{align}
E(t)\le2C_0E(0)\le C\varepsilon^2.
\label{closed}
\end{align}
Since the energy of a smooth solution is continuous in time,
this improvement extends \eqref{closed} throughout its interval
of existence. If $E(0)=0$, the $L^2$ energy identity gives the zero solution.

Applying \eqref{closed} to each global approximate solution
$(u_N,\theta_N)$ and using
\[
\|(J_Nu_0,J_N\theta_0)\|_{H^2(\mathbb R^3)}\le\|(u_0,\theta_0)\|_{H^2(\mathbb R^3)},
\]
we obtain the following bound, with a constant independent of $N$:
\begin{align}
&\sup_{t\ge0}\left(\|u_N(t)\|_{H^2(\mathbb R^3)}^2
+\|\theta_N(t)\|_{H^2(\mathbb R^3)}^2\right)\notag\\
&+\int_0^\infty\left(\nu\|\nabla_hu_N(t)\|_{H^2(\mathbb R^3)}^2
+\kappa\|\partial_3\theta_N(t)\|_{H^2(\mathbb R^3)}^2\right)\,dt
\le C\|(u_0,\theta_0)\|_{H^2(\mathbb R^3)}^2.
\label{eq:approximation-bound}
\end{align}

\subsection{Passage to the limit and strong time continuity}
\label{sec:construction}
Fix $T>0$. We first show that $(u_N,\theta_N)$ is a Cauchy sequence in
$C([0,T];L^2(\mathbb R^3))$. Rewrite \eqref{eq:approximate-system} in the
projected form of \eqref{system}, with the additional right-hand
sides
\[
R_N^u=(\mathrm{Id}-J_N)\mathbb P(u_N\cdot\nabla u_N),\qquad
R_N^\theta=(\mathrm{Id}-J_N)(u_N\cdot\nabla\theta_N).
\]
The standard Sobolev multiplication estimate
(see~\cite[Section~2.8]{BCD2011}) gives
\begin{align*}
\|u_N\cdot\nabla u_N\|_{H^1(\mathbb R^3)}
&\le C\|u_N\|_{H^2(\mathbb R^3)}^2,\\
\|u_N\cdot\nabla\theta_N\|_{H^1(\mathbb R^3)}
&\le C\|u_N\|_{H^2(\mathbb R^3)}
       \|\theta_N\|_{H^2(\mathbb R^3)}.
\end{align*}
Combining these estimates with the Fourier tail bound
$\|(\mathrm{Id}-J_N)f\|_{L^2(\mathbb R^3)}
\le N^{-1}\|\nabla f\|_{L^2(\mathbb R^3)}$
and \eqref{eq:approximation-bound}, we obtain
\begin{align*}
&\sup_{0\le t\le T}
\left(\|R_N^u(t)\|_{L^2(\mathbb R^3)}+\|R_N^\theta(t)\|_{L^2(\mathbb R^3)}\right)
\\
\le&\frac{C}{N}\sup_{0\le t\le T}
\left(\|u_N(t)\|_{H^2(\mathbb R^3)}^2
+\|u_N(t)\|_{H^2(\mathbb R^3)}\|\theta_N(t)\|_{H^2(\mathbb R^3)}\right)\\
\le&\frac{C}{N}\|(u_0,\theta_0)\|_{H^2(\mathbb R^3)}^2.
\end{align*}
Apply the difference energy estimate proved in
Subsection~\ref{sec:uniqueness} to the $N$-th and $M$-th
approximations, retaining these two residuals. Young's inequality
and Gronwall's inequality give
\begin{align*}
&\sup_{0\le t\le T}
\left(\|u_N(t)-u_M(t)\|_{L^2(\mathbb R^3)}^2
+\|\theta_N(t)-\theta_M(t)\|_{L^2(\mathbb R^3)}^2\right)\\
&+\int_0^T\left(\nu\|\nabla_h(u_N-u_M)\|_{L^2(\mathbb R^3)}^2
+\kappa\|\partial_3(\theta_N-\theta_M)\|_{L^2(\mathbb R^3)}^2\right)\,dt\\
\le& C_T\left[
\|(J_N-J_M)u_0\|_{L^2(\mathbb R^3)}^2
+\|(J_N-J_M)\theta_0\|_{L^2(\mathbb R^3)}^2
+(N^{-2}+M^{-2})\|(u_0,\theta_0)\|_{H^2(\mathbb R^3)}^4\right].
\end{align*}
Here $C_T$ is independent of $N$ and $M$.
Thus $(u_N,\theta_N)$ converges in $C([0,T];L^2(\mathbb R^3))$ to a pair
$(u,\theta)$. Lemma~\ref{lem:sobolev-interpolation}, together with
\eqref{eq:approximation-bound}, then gives convergence in
$C([0,T];H^s(\mathbb R^3))$ for every $0\le s<2$.
Taking $\frac32<s<2$ allows us to pass to the limit in the nonlinear products
in $C([0,T];L^2(\mathbb R^3))$. Weak convergence of the dissipative terms shows that the limit
satisfies the projected form of \eqref{system}. The pressure is recovered,
up to an additive function of time, from
\[
\nabla p=(\mathrm{Id}-\mathbb P)(\theta e_3-u\cdot\nabla u).
\]
Thus, $(u,\theta,p)$ satisfies \eqref{system}. Weak lower
semicontinuity gives \eqref{main-bound} and
\[
(u,\theta)\in L^\infty(0,T;H^2(\mathbb R^3)),\qquad
\nabla_hu,\ \partial_3\theta\in L^2(0,T;H^2(\mathbb R^3)).
\]
Applying the same multiplication estimate to $(u,\theta)$
and using the equations and the preceding bounds, we obtain
$\partial_tu,\partial_t\theta\in L^2(0,T;H^1(\mathbb R^3))$.
Hence the limit has a representative in $C([0,T];H^1(\mathbb R^3))\cap C_w([0,T];H^2(\mathbb R^3))$
with the prescribed initial data.

We now prove strong continuity at the top order. Applying the Cauchy--Schwarz inequality in Fourier space yields
\begin{align*}
\|\nabla u\|_{L^\infty(\mathbb R^3)}
&\le C\left(\int_{\mathbb R^3}
\frac{|\xi|^2}{(1+|\xi|^2)^2(1+|\xi_h|^2)}\,d\xi\right)^{\frac12}
\left(\|u\|_{H^2(\mathbb R^3)}^2+\|\nabla_hu\|_{H^2(\mathbb R^3)}^2\right)^{\frac12}\\
&\le C\left(\|u\|_{H^2(\mathbb R^3)}+\|\nabla_hu\|_{H^2(\mathbb R^3)}\right).
\end{align*}
The integral is finite: integration in $\xi_3$ bounds it by
$C\int_{\mathbb R^2}(1+|\xi_h|^2)^{-\frac32}\,d\xi_h$.
Consequently, $u\in L^2(0,T;W^{1,\infty}(\mathbb R^3))$.
For $i=1,2,3$, Lemma~\ref{lem:GN} applied in the
horizontal variables, followed by the Cauchy--Schwarz
inequality in $x_3$, yields
\begin{align}
\|\partial_i^2u\|_{L^2_{x_3}(\mathbb R)L^4_{x_h}(\mathbb R^2)}
&\le C\|\partial_i^2u\|_{L^2(\mathbb R^3)}^{\frac{1}{2}}
\|\nabla_h\partial_i^2u\|_{L^2(\mathbb R^3)}^{\frac{1}{2}}\notag\\
&\le C\|u\|_{H^2(\mathbb R^3)}^{\frac{1}{2}}
\|\nabla_hu\|_{H^2(\mathbb R^3)}^{\frac{1}{2}}.
\label{eq:continuity-u-mixed}
\end{align}
Using the embedding
$H^1(\mathbb R^2)\hookrightarrow L^4(\mathbb R^2)$
and the one-dimensional interpolation inequality
with values in $H^1(\mathbb R^2)$, we obtain
\begin{align}
\|\nabla\theta\|_{L^\infty_{x_3}(\mathbb R)L^4_{x_h}(\mathbb R^2)}
&\le C\|\nabla\theta\|_{L^\infty_{x_3}(\mathbb R)H^1_{x_h}(\mathbb R^2)}
\notag\\
&\le C
\|\nabla\theta\|_{L^2_{x_3}(\mathbb R)H^1_{x_h}(\mathbb R^2)}^{\frac{1}{2}}
\|\partial_3\nabla\theta\|_{L^2_{x_3}(\mathbb R)H^1_{x_h}(\mathbb R^2)}^{\frac{1}{2}}
\notag\\
&\le C\|\theta\|_{H^2(\mathbb R^3)}^{\frac{1}{2}}
\|\partial_3\theta\|_{H^2(\mathbb R^3)}^{\frac{1}{2}}.
\label{eq:continuity-theta-mixed}
\end{align}
Here $H^1_{x_h}(\mathbb R^2)$ denotes the Sobolev space
$H^1(\mathbb R^2)$ in the horizontal variables.

By H\"older's inequality,
\eqref{eq:continuity-u-mixed} and
\eqref{eq:continuity-theta-mixed},
\begin{align*}
\|(\partial_i^2u\cdot\nabla)\theta\|_{L^2(\mathbb R^3)}
&\le
\|\partial_i^2u\|_{L^2_{x_3}(\mathbb R)L^4_{x_h}(\mathbb R^2)}
\|\nabla\theta\|_{L^\infty_{x_3}(\mathbb R)L^4_{x_h}(\mathbb R^2)}\\
&\le C
\|u\|_{H^2(\mathbb R^3)}^{\frac{1}{2}}
\|\theta\|_{H^2(\mathbb R^3)}^{\frac{1}{2}}
\|\nabla_hu\|_{H^2(\mathbb R^3)}^{\frac{1}{2}}
\|\partial_3\theta\|_{H^2(\mathbb R^3)}^{\frac{1}{2}}.
\end{align*}
Squaring and integrating in time, we obtain
\begin{align*}
&\int_0^T
\|(\partial_i^2u\cdot\nabla)\theta\|_{L^2(\mathbb R^3)}^2\,dt
\\
\le&
C\sup_{0\le t\le T}
\bigl(\|u(t)\|_{H^2(\mathbb R^3)}\|\theta(t)\|_{H^2(\mathbb R^3)}\bigr)
\left(\int_0^T\|\nabla_hu\|_{H^2(\mathbb R^3)}^2\,dt\right)^{\frac{1}{2}}
\left(\int_0^T\|\partial_3\theta\|_{H^2(\mathbb R^3)}^2\,dt\right)^{\frac{1}{2}}
<\infty.
\end{align*}
The remaining differentiated nonlinear terms satisfy
\begin{align*}
\|((\partial_i u\cdot\nabla)\partial_i u)\|_{L^2(\mathbb R^3)}
+\|((\partial_i^2u\cdot\nabla)u)\|_{L^2(\mathbb R^3)}
\le& C\|\nabla u\|_{L^\infty(\mathbb R^3)}\|u\|_{H^2(\mathbb R^3)},\\
\|((\partial_i u\cdot\nabla)\partial_i\theta)\|_{L^2(\mathbb R^3)}
\le& C\|\nabla u\|_{L^\infty(\mathbb R^3)}\|\theta\|_{H^2(\mathbb R^3)}.
\end{align*}
The differentiated equations are
\[
\left\{
\begin{aligned}
&\partial_t\partial_i^2u+u\cdot\nabla\partial_i^2u
+\nabla\partial_i^2p-\nu\Delta_h\partial_i^2u
=\partial_i^2\theta\,e_3
-2((\partial_i u\cdot\nabla)\partial_i u)
-((\partial_i^2u\cdot\nabla)u),\\
&\partial_t\partial_i^2\theta+u\cdot\nabla\partial_i^2\theta
-\kappa\partial_{33}\partial_i^2\theta
=-\partial_i^2u_3
-2((\partial_i u\cdot\nabla)\partial_i\theta)
-((\partial_i^2u\cdot\nabla)\theta).
\end{aligned}
\right.
\]
All terms on the right belong to $L^2(0,T;L^2(\mathbb R^3))$.

For completeness, let $J_\delta$ be convolution with a standard
spatial mollifier. For any of these second derivatives $w$, define
\[
[J_\delta,u\cdot\nabla]w
:=J_\delta(u\cdot\nabla w)
-u\cdot\nabla(J_\delta w).
\]
The Friedrichs commutator estimate gives
\[
\|[J_\delta,u\cdot\nabla]w\|_{L^2(\mathbb R^3)}
\le C\|\nabla u\|_{L^\infty(\mathbb R^3)}\|w\|_{L^2(\mathbb R^3)},\qquad
[J_\delta,u\cdot\nabla]w\longrightarrow0
\quad\hbox{in }L^1(0,T;L^2(\mathbb R^3)).
\]
The convergence follows first for smooth $w$, and then by
density and the displayed bound. For fixed $\delta$, the mollified derivatives are absolutely
continuous into $L^2$ because $\partial_tu,\partial_t\theta
\in L^2(0,T;H^1(\mathbb R^3))$. Mollify each differentiated equation, test it against the mollified derivative, and integrate
between $0$ and $t$. The transport contribution vanishes by
$\nabla\cdot u=0$, and the pressure contribution vanishes
because $\nabla\cdot\partial_i^2u=0$.
The sources converge in $L^2(0,T;L^2(\mathbb R^3))$, the commutators converge
in $L^1(0,T;L^2(\mathbb R^3))$, and the dissipative derivatives converge in
$L^2(0,T;L^2(\mathbb R^3))$. Letting $\delta\to0$ therefore gives the
corresponding $L^2$ energy identities for every $t\in[0,T]$.
Adding them gives
\begin{align*}
&\sum_{i=1}^3\left(\|\partial_i^2u(t)\|_{L^2(\mathbb R^3)}^2
+\|\partial_i^2\theta(t)\|_{L^2(\mathbb R^3)}^2\right)+2\int_0^t\sum_{i=1}^3
\left(\nu\|\nabla_h\partial_i^2u\|_{L^2(\mathbb R^3)}^2
+\kappa\|\partial_3\partial_i^2\theta\|_{L^2(\mathbb R^3)}^2\right)\,d\tau\\
=&\sum_{i=1}^3\left(\|\partial_i^2u_0\|_{L^2(\mathbb R^3)}^2
+\|\partial_i^2\theta_0\|_{L^2(\mathbb R^3)}^2\right)
+2\int_0^t(I_1+I_2+I_3+I_4)(\tau)\,d\tau.
\end{align*}
Since the integrands belong to $L^1(0,T)$ by the estimates above,
the energy identity yields, for every $t_0\in[0,T]$,
\[
\lim_{\substack{t\to t_0\\ t\in[0,T]}}
\sum_{i=1}^{3}
\left(
\|\partial_i^2u(t)\|_{L^2(\mathbb R^3)}^{2}
+\|\partial_i^2\theta(t)\|_{L^2(\mathbb R^3)}^{2}
\right)
=
\sum_{i=1}^{3}
\left(
\|\partial_i^2u(t_0)\|_{L^2(\mathbb R^3)}^{2}
+\|\partial_i^2\theta(t_0)\|_{L^2(\mathbb R^3)}^{2}
\right).
\]
The weak $L^2$ continuity of the second derivatives then yields
their joint strong $L^2$ continuity.
Together with the continuity of $(u,\theta)$ in $H^1$ and the equivalence
of the directional and standard $H^2$ norms, this proves
\[
(u,\theta)\in C([0,T];H^2(\mathbb R^3)).
\]
Since $T>0$ was arbitrary, the solution is global with the
regularity asserted in Theorem~\ref{main}.

\subsection{Uniqueness}\label{sec:uniqueness}
Let $(u^{(1)},\theta^{(1)})$ and $(u^{(2)},\theta^{(2)})$ be two
solutions on $[0,T]$ in the regularity class specified above,
with the same initial data.
We estimate their difference using the anisotropic dissipation.
We decompose the nonlinear terms as
\begin{align*}
u^{(1)}\cdot\nabla u^{(1)}-u^{(2)}\cdot\nabla u^{(2)}
&=u^{(1)}\cdot\nabla(u^{(1)}-u^{(2)})
+(u^{(1)}-u^{(2)})\cdot\nabla u^{(2)},\\
u^{(1)}\cdot\nabla\theta^{(1)}-u^{(2)}\cdot\nabla\theta^{(2)}
&=u^{(1)}\cdot\nabla(\theta^{(1)}-\theta^{(2)})
+(u^{(1)}-u^{(2)})\cdot\nabla\theta^{(2)}.
\end{align*}
Multiply the velocity difference equation by $u^{(1)}-u^{(2)}$
and the temperature difference equation by $\theta^{(1)}-\theta^{(2)}$,
then integrate over $\R^3$. Integration by parts and incompressibility
eliminate the principal \rev{transport terms}, and the linear coupling terms cancel.
\rev{Lemma~\ref{second-order-products}(i) and Young's inequality give}
\begin{align*}
&\left|\int_{\R^3}
\bigl((u^{(1)}-u^{(2)})\cdot\nabla u^{(2)}\bigr)
\cdot(u^{(1)}-u^{(2)})\dd\right|\\
\le{}& \|u^{(1)}-u^{(2)}\|_{L^2_{x_3}(\mathbb R)L^2_{x_2}(\mathbb R)L^\infty_{x_1}(\mathbb R)}
\|\nabla u^{(2)}\|_{L^\infty_{x_3}(\mathbb R)L^2_{x_h}(\mathbb R^2)}\|u^{(1)}-u^{(2)}\|_{L^2_{x_3}(\mathbb R)L^\infty_{x_2}(\mathbb R)L^2_{x_1}(\mathbb R)}\\
\le{}& C\|u^{(1)}-u^{(2)}\|_{L^2(\mathbb R^3)}
\|\partial_1(u^{(1)}-u^{(2)})\|_{L^2(\mathbb R^3)}^{\frac{1}{2}}
\|\partial_2(u^{(1)}-u^{(2)})\|_{L^2(\mathbb R^3)}^{\frac{1}{2}}\\
&\times\|\nabla u^{(2)}\|_{L^2(\mathbb R^3)}^{\frac{1}{2}}
\|\partial_3\nabla u^{(2)}\|_{L^2(\mathbb R^3)}^{\frac{1}{2}}\\
\le{}& C\|u^{(2)}\|_{H^2(\mathbb R^3)}
\|u^{(1)}-u^{(2)}\|_{L^2(\mathbb R^3)}
\|\nabla_h(u^{(1)}-u^{(2)})\|_{L^2(\mathbb R^3)}\\
\le{}& \frac{\nu}{4}\|\nabla_h(u^{(1)}-u^{(2)})\|_{L^2(\mathbb R^3)}^2
+C\|u^{(2)}\|_{H^2(\mathbb R^3)}^2\|u^{(1)}-u^{(2)}\|_{L^2(\mathbb R^3)}^2.
\end{align*}
For the temperature term, the same inequalities yield
\begin{align*}
&\left|\int_{\R^3}
\bigl((u^{(1)}-u^{(2)})\cdot\nabla\theta^{(2)}\bigr)
(\theta^{(1)}-\theta^{(2)})\dd\right|\\
\le{}& \|u^{(1)}-u^{(2)}\|_{L^2_{x_3}(\mathbb R)L^2_{x_2}(\mathbb R)L^\infty_{x_1}(\mathbb R)}
\|\nabla\theta^{(2)}\|_{L^2_{x_3}(\mathbb R)L^\infty_{x_2}(\mathbb R)L^2_{x_1}(\mathbb R)}\|\theta^{(1)}-\theta^{(2)}\|_{L^\infty_{x_3}(\mathbb R)L^2_{x_h}(\mathbb R^2)}\\
\le{}& C\|u^{(1)}-u^{(2)}\|_{L^2(\mathbb R^3)}^{\frac{1}{2}}
\|\partial_1(u^{(1)}-u^{(2)})\|_{L^2(\mathbb R^3)}^{\frac{1}{2}}
\|\nabla\theta^{(2)}\|_{L^2(\mathbb R^3)}^{\frac{1}{2}}
\|\partial_2\nabla\theta^{(2)}\|_{L^2(\mathbb R^3)}^{\frac{1}{2}}\\
&\times\|\theta^{(1)}-\theta^{(2)}\|_{L^2(\mathbb R^3)}^{\frac{1}{2}}
\|\partial_3(\theta^{(1)}-\theta^{(2)})\|_{L^2(\mathbb R^3)}^{\frac{1}{2}}\\
\le{}& C\|\theta^{(2)}\|_{H^2(\mathbb R^3)}
\|u^{(1)}-u^{(2)}\|_{L^2(\mathbb R^3)}^{\frac{1}{2}}
\|\nabla_h(u^{(1)}-u^{(2)})\|_{L^2(\mathbb R^3)}^{\frac{1}{2}}\\
&\times\|\theta^{(1)}-\theta^{(2)}\|_{L^2(\mathbb R^3)}^{\frac{1}{2}}
\|\partial_3(\theta^{(1)}-\theta^{(2)})\|_{L^2(\mathbb R^3)}^{\frac{1}{2}}\\
\le{}& C\|\theta^{(2)}\|_{H^2(\mathbb R^3)}
\left(\|u^{(1)}-u^{(2)}\|_{L^2(\mathbb R^3)}^2
+\|\theta^{(1)}-\theta^{(2)}\|_{L^2(\mathbb R^3)}^2\right)^{\frac{1}{2}}\\
&\times\left(\nu\|\nabla_h(u^{(1)}-u^{(2)})\|_{L^2(\mathbb R^3)}^2
+\kappa\|\partial_3(\theta^{(1)}-\theta^{(2)})\|_{L^2(\mathbb R^3)}^2
\right)^{\frac{1}{2}}\\
\le{}& \frac{\nu}{4}\|\nabla_h(u^{(1)}-u^{(2)})\|_{L^2(\mathbb R^3)}^2
+\frac{\kappa}{4}\|\partial_3(\theta^{(1)}-\theta^{(2)})\|_{L^2(\mathbb R^3)}^2\\
&+C\|\theta^{(2)}\|_{H^2(\mathbb R^3)}^2
\left(\|u^{(1)}-u^{(2)}\|_{L^2(\mathbb R^3)}^2
+\|\theta^{(1)}-\theta^{(2)}\|_{L^2(\mathbb R^3)}^2\right).
\end{align*}
\rev{Substituting these bounds} into the difference energy identity yields
\begin{align*}
&\frac{d}{dt}
\left(\|u^{(1)}-u^{(2)}\|_{L^2(\mathbb R^3)}^2
+\|\theta^{(1)}-\theta^{(2)}\|_{L^2(\mathbb R^3)}^2\right)\\
&\quad+\nu\|\nabla_h(u^{(1)}-u^{(2)})\|_{L^2(\mathbb R^3)}^2
+\kappa\|\partial_3(\theta^{(1)}-\theta^{(2)})\|_{L^2(\mathbb R^3)}^2\\
\le{}& C
\left(\|u^{(2)}\|_{H^2(\mathbb R^3)}^2+\|\theta^{(2)}\|_{H^2(\mathbb R^3)}^2\right)
\left(\|u^{(1)}-u^{(2)}\|_{L^2(\mathbb R^3)}^2
+\|\theta^{(1)}-\theta^{(2)}\|_{L^2(\mathbb R^3)}^2\right).
\end{align*}
Since the initial data coincide, Gronwall's inequality yields
$u^{(1)}=u^{(2)}$ and $\theta^{(1)}=\theta^{(2)}$ on $[0,T]$.
This proves uniqueness and completes the proof of Theorem~\ref{main}.

\appendix
\section{Proof of Lemma~\ref{dyadic-product}}\label{app:dyadic-product-proof}
\begin{proof}
\begingroup
We first work with finite horizontal frequency sums.
Bony's decomposition~\cite{BCD2011} gives
\begin{align*}
fg={}&\sum_q\sum_{\ell\le q-2}(\Delta_\ell^hf)(\Delta_q^hg)
+\sum_q\sum_{\ell\le q-2}(\Delta_q^hf)(\Delta_\ell^hg)
+\sum_q\sum_{|\ell-q|\le1}(\Delta_q^hf)(\Delta_\ell^hg).
\end{align*}
The first two sums contribute only when $|j-q|\le N_0$,
and the third only when $j\le q+N_0$,
where $N_0$ depends on the partition.

For the first sum, H\"older's inequality and the horizontal Bernstein's inequalities give
\[
\|(\Delta_\ell^hf)(\Delta_q^hg)\|_{L^2(\mathbb R^3)}
\le \|\Delta_\ell^hf\|_{L^\infty(\mathbb R^3)}
     \|\Delta_q^hg\|_{L^2(\mathbb R^3)}
\le C2^\ell
\|\Delta_\ell^hf\|_{L^\infty_{x_3}(\mathbb R)L^2_{x_h}(\mathbb R^2)}
\|\Delta_q^hg\|_{L^2(\mathbb R^3)}.
\]
Set $m\mathrel{\coloneqq}q-\ell\ge2$. Cauchy--Schwarz inequality in $q$ and
$\sum_{m\ge2}2^{-\frac{m}{2}}<\infty$ yield
\begin{align*}
&\sum_j2^{rj}\left\|\Delta_j^h
 \left(\sum_q\sum_{\ell\le q-2}
 (\Delta_\ell^hf)(\Delta_q^hg)\right)\right\|_{L^2(\mathbb R^3)}\\
\le& C\sum_q\sum_{\ell\le q-2}2^{rq+\ell}
 \|\Delta_\ell^hf\|_{L^\infty_{x_3}(\mathbb R)L^2_{x_h}(\mathbb R^2)}
 \|\Delta_q^hg\|_{L^2(\mathbb R^3)}\\
=& C\sum_{m\ge2}2^{-\frac{m}{2}}\sum_q
 \left(2^{\frac{q-m}{2}}
 \|\Delta_{q-m}^hf\|_{L^\infty_{x_3}(\mathbb R)L^2_{x_h}(\mathbb R^2)}\right)
 \left(2^{(r+\frac{1}{2})q}\|\Delta_q^hg\|_{L^2(\mathbb R^3)}\right)\\
\le& C\left(\sum_q2^q
 \|\Delta_q^hf\|_{L^\infty_{x_3}(\mathbb R)L^2_{x_h}(\mathbb R^2)}^2\right)^{\frac{1}{2}}
 \|\Lambda_h^{r+\frac{1}{2}}g\|_{L^2(\mathbb R^3)}.
\end{align*}
Here we used the change of index $q-m\mapsto q$ and
$\sum_q2^{2sq}\|\Delta_q^hg\|_{L^2(\mathbb R^3)}^2
\le C\|\Lambda_h^sg\|_{L^2(\mathbb R^3)}^2$, which follows from
Plancherel's identity and finite overlap for $s=\frac{1}{2},r+\frac{1}{2}$.

For the second sum, place $\Delta_q^hf$ in
$L^\infty_{x_3}(\mathbb R)L^2_{x_h}(\mathbb R^2)$ and $\Delta_\ell^hg$ in
$L^2_{x_3}(\mathbb R)L^\infty_{x_h}(\mathbb R^2)$. Applying Bernstein to the latter
and repeating the same summation gives
\begin{align*}
&\sum_j2^{rj}\left\|\Delta_j^h
 \left(\sum_q\sum_{\ell\le q-2}
 (\Delta_q^hf)(\Delta_\ell^hg)\right)\right\|_{L^2(\mathbb R^3)}\\
\le& C\sum_q\sum_{\ell\le q-2}2^{rq+\ell}
 \|\Delta_q^hf\|_{L^\infty_{x_3}(\mathbb R)L^2_{x_h}(\mathbb R^2)}
 \|\Delta_\ell^hg\|_{L^2(\mathbb R^3)}\\
\le& C\left(\sum_q2^{(2r+1)q}
 \|\Delta_q^hf\|_{L^\infty_{x_3}(\mathbb R)L^2_{x_h}(\mathbb R^2)}^2\right)^{\frac{1}{2}}
 \|\Lambda_h^{\frac{1}{2}}g\|_{L^2(\mathbb R^3)}.
\end{align*}

For the third sum, Bernstein's and H\"older's inequalities give
\begin{align*}
\|\Delta_j^h((\Delta_q^hf)(\Delta_\ell^hg))\|_{L^2(\mathbb R^3)}
&\le C2^j
 \|(\Delta_q^hf)(\Delta_\ell^hg)\|_{L^2_{x_3}(\mathbb R)L^1_{x_h}(\mathbb R^2)}\\
&\le C2^j
 \|\Delta_q^hf\|_{L^\infty_{x_3}(\mathbb R)L^2_{x_h}(\mathbb R^2)}
 \|\Delta_\ell^hg\|_{L^2(\mathbb R^3)}.
\end{align*}
Using $\sum_{j\le q+N_0}2^{(r+1)j}\le C2^{(r+1)q}$
and the Cauchy--Schwarz inequality, we obtain
\begin{align*}
&\sum_j2^{rj}\left\|\Delta_j^h
 \left(\sum_q\sum_{|\ell-q|\le1}
 (\Delta_q^hf)(\Delta_\ell^hg)\right)\right\|_{L^2(\mathbb R^3)}\\
\le& C\sum_q2^{(r+1)q}
 \|\Delta_q^hf\|_{L^\infty_{x_3}(\mathbb R)L^2_{x_h}(\mathbb R^2)}
 \sum_{|\ell-q|\le1}\|\Delta_\ell^hg\|_{L^2(\mathbb R^3)}\\
\le& C\left(\sum_q2^q
 \|\Delta_q^hf\|_{L^\infty_{x_3}(\mathbb R)L^2_{x_h}(\mathbb R^2)}^2\right)^{\frac{1}{2}}
 \|\Lambda_h^{r+\frac{1}{2}}g\|_{L^2(\mathbb R^3)}.
\end{align*}
The last step also uses Plancherel's identity and the fact
that each block of $g$ appears in at most three adjacent sums.
Adding these bounds proves \eqref{eq:weighted-product}.

For general $f,g$, truncate their horizontal decompositions at $|q|\le N$.
The truncations converge in $L^2$, their products converge in $L^1$,
and finite overlap bounds the right-hand sides uniformly in $N$.
Weak lower semicontinuity for each output block and Fatou's lemma
then give the result.
\endgroup
\end{proof}

{\bf Acknowledgements}
L. Du is supported by National Natural Science Foundation of China under Grants 12125102, 12526202, 12671245, 12631009.

{\bf Declarations}

{\bf Conflict of interest} The authors declare no conflict of interests.

{\bf Data availability} No data was used in this research.

{\bf AI declaration} OpenAI's GPT was used to assist with language editing, consistency checking, and the organization of the manuscript. The authors are responsible for the mathematical content and conclusions of the article.
\raggedbottom

\end{document}